\documentclass[reqno]{amsart}

\usepackage[english]{babel}
\usepackage{amsmath,amsfonts,amssymb,amsthm}
\usepackage[all]{xy}
\usepackage{subcaption}
\usepackage{float}
\usepackage{mathrsfs}

\usepackage[letterpaper,top=2cm,bottom=2cm,left=3cm,right=3cm,marginparwidth=1.75cm]{geometry}

\usepackage{amsmath}
\usepackage{graphicx}
\usepackage[colorlinks=true, allcolors=blue]{hyperref}
\usepackage{tikz}
\usepackage[textwidth=2.5cm]{todonotes}
\counterwithin{figure}{section}
\counterwithin{table}{section}
\newtheorem{theorem}{Theorem}[section]
\newtheorem*{theorem*}{Theorem}
\newtheorem{corollary}[theorem]{Corollary}
\newtheorem*{corollary*}{Corollary}

\newtheorem*{conjecture*}{Conjecture}
\newtheorem{lemma}[theorem]{Lemma}

\newtheorem{proposition}[theorem]{Proposition}
\newtheorem*{proposition*}{Proposition}

\theoremstyle{definition}
\newtheorem{definition}[theorem]{Definition}
\newtheorem*{definition*}{Definition}

\newtheorem*{example*}{Example}
\newtheorem{remark}[theorem]{Remark}

\newtheorem*{notation*}{Notation}

\newtheorem{assumption}[theorem]{Assumption}
\newtheorem*{assumption*}{Assumption}

\def\O{\mathcal{O}}
\def\Y{\mathcal{Y}}
\def\X{\mathcal{X}}
\def\Yst{\mathcal{Y}^{{\rm st}}}
\def\Yb{\overline{Y}}
\def\Xb{\overline{X}}

\def\Aut{\operatorname{Aut}}
\def\Spec{\operatorname{Spec}}
\def\PP{\mathbb{P}}

\def\C{Y}
\def\ZZ{\mathbb Z}
\def\QQ{\mathbb Q}
\def\cc{\mathbb C}

\def\R{\mathscr{R}}
\def\s{\mathfrak s}

\def\D{\overline{D}}

\DeclareMathOperator{\Char}{char}
\DeclareMathOperator{\Gal}{Gal}
\DeclareMathOperator{\Jac}{Jac}
\DeclareMathOperator{\Cl}{Cl}
\DeclareMathOperator{\lcm}{lcm}
\DeclareMathOperator{\Sp}{Sp}
\DeclareMathOperator{\HH}{H}

\DeclareMathOperator{\genus}{g}

\newcommand{\Cnsp}{\widehat{\C}}
\newcommand{\mubb}{\mbox{$\raisebox{-0.59ex}
  {$l$}\hspace{-0.18em}\mu\hspace{-0.88em}\raisebox{-0.98ex}{\scalebox{2}
  {$\color{white}.$}}\hspace{-0.416em}\raisebox{+0.88ex}
  {$\color{white}.$}\hspace{0.46em}$}{}}

\usetikzlibrary{snakes,fit,positioning,calc}

\definecolor{amethyst}{rgb}{0.6, 0.4, 0.8}
\definecolor{atomictangerine}{rgb}{1.0, 0.6, 0.4}
\definecolor{deeppeach}{rgb}{1.0, 0.8, 0.64}
\definecolor{eggshell}{rgb}{0.94, 0.92, 0.84}
\definecolor{lightapricot}{rgb}{0.99, 0.84, 0.69}
\definecolor{lemonchiffon}{rgb}{1.0, 0.98, 0.8}
\definecolor{roundabout}{rgb}{1.0, 0.91, 0.75}

\def\rootsep{0.03}               
\def\clustersep{0.06}            
\def\cnamescale{0.4}             
\def\cdepthscale{0.4}            
\def\cltopskip{1pt}              
\def\clbottomskip{1pt}           

\def\rootscale{0.5}   \def\rootcolor{amethyst}

\usepackage{pbox}
\tikzset{
  root/.style = {circle,scale=\rootscale,ball color=\rootcolor},
    rc/.style 2 args = {right=#1*1.5*\clustersep of {#2.east|-first},root}, rr/.style = {right=\rootsep of {#1.east|-first},root},
  roott/.style = {circle,inner sep=-2pt,minimum size=5pt,black,font=\ttfamily\footnotesize},
    rct/.style 2 args = {right=#1*1.5*\clustersep of {#2.east|-first},roott}, rrt/.style = {right=\rootsep of {#1.east|-first},roott},
  cluster/.style = {draw=blue!70,thick,rounded corners,inner sep=22*\clustersep,outer xsep=22*\clustersep,fit=#1},
  clabel/.style  = {anchor=west,scale=\cdepthscale,black,inner sep=0,outer xsep=1,outer ysep=0},
  clabelL/.style = {above right=-\clustersep of #1t.north east,clabel},
  clabelD/.style = {below right=-\clustersep of #1t.south east,clabel},
  clouter/.style = {inner sep=0,outer sep=0,fit=#1}
}

\def\Cluster #1 = #2;{\node[cluster=#2] (#1) {};}
\def\ClusterL #1[#2] = #3;{
  \node[cluster=#3] (#1t) {}; \node[clabelL=#1] (#1l) {$#2$}; \node[clouter=(#1t)(#1l)] (#1) {};}
\def\ClusterD #1[#2] = #3;{
  \node[cluster=#3] (#1t) {}; \node[clabelD=#1] (#1d) {$#2$}; \node[clouter=(#1t)(#1d)] (#1) {};}
\def\ClusterLD #1[#2][#3] = #4;{
  \node[cluster=#4] (#1t) {}; \node[clabelL=#1] (#1l) {$#2$};
  \node[clabelD=#1] (#1d) {$#3$}; \node[clouter=(#1t)(#1l)(#1d)] (#1) {};}
\def\ClusterLDName #1[#2][#3][#4] = #5;{
  \node[cluster=#5] (#1t) {}; \node[clabelL=#1] (#1l) {$#2$};
  \node[clabelD=#1] (#1d) {$#3$};
  \node[scale=\cnamescale,above=\clustersep/3 of #1t,inner sep=0, outer sep=0] (#1n) {$#4$};
  \node[clouter=(#1l)(#1d)(#1t)] (#1) {};}

\newcommand{\Root}[4][]{
  \ifx\relax#2\relax\node[rr#1=#3] (#4) {};\else\node[rc#1={#2}{#3}] (#4) {};\fi}
\newcommand{\RootT}[5][]{
  \ifx\relax#2\relax\node[rrt#1=#3] (#4) {#5};\else\node[rct#1={#2}{#3}] (#4) {#5};\fi}

\long\def\clusterpicture#1\endclusterpicture{\pb{\vbox to \cltopskip{\vfill}\\%
  \begin{tikzpicture}\node[coordinate] (first) {};#1\end{tikzpicture}\\[-11pt]\vbox to \clbottomskip{\vfill}}}
\long\def\clusterpictureopt#1#2\endclusterpicture{\pb{\vbox to \cltopskip{\vfill}\\%
  \begin{tikzpicture}[#1]\node[coordinate] (first) {};#2\end{tikzpicture}\\[-11pt]\vbox to \clbottomskip{\vfill}}}

\def\pb#1{\pbox[c]{\textwidth}{\hfil #1\hfil}}

  \definecolor{c5}{RGB}{246,99,20}

\newcommand{\rtwoset}{\def\rootscale{0.66}\def\rootsep{0.06}%
  \def\clustersep{0.085}\def\cdepthscale{0.55}}
\newcommand{\rtwoA}{\begin{minipage}[c]{2.9cm}\centering\rtwoset
  \clusterpicture
  \Root {} {first} {r1}; \Root {3} {r1} {r2};
  \Root {3} {r2} {r3};   \Root {3} {r3} {r4};
  \endclusterpicture\end{minipage}}
\newcommand{\rtwoB}{\begin{minipage}[c]{2.9cm}\centering\rtwoset
  \clusterpicture
  \Root {} {first} {r1}; \Root {} {r1} {r2};
  \Root {5} {r2} {r3};   \Root {3} {r3} {r4};
  \Cluster c1 = (r1)(r2);
  \endclusterpicture\end{minipage}}
\newcommand{\rtwoC}{\begin{minipage}[c]{2.9cm}\centering\rtwoset
  \clusterpicture
  \Root {} {first} {r1}; \Root {} {r1} {r2};
  \Root {} {r2} {r3};    \Root {5} {r3} {r4};
  \Cluster c1 = (r1)(r3);
  \endclusterpicture\end{minipage}}
\newcommand{\rtwoD}{\begin{minipage}[c]{2.9cm}\centering\rtwoset
  \clusterpicture
  \Root {} {first} {r1}; \Root {} {r1} {r2};
  \Root {5} {r2} {r3};   \Root {5} {r3} {r4};
  \Cluster c1 = (r1)(r2);
  \Cluster c2 = (c1)(r3);
  \endclusterpicture\end{minipage}}
\newcommand{\rtwoE}{\begin{minipage}[c]{2.9cm}\centering\rtwoset
  \clusterpicture
  \Root {} {first} {r1}; \Root {} {r1} {r2};
  \Root {7} {r2} {r3};   \Root {} {r3} {r4};
  \Cluster c1 = (r1)(r2);
  \Cluster c2 = (r3)(r4);
  \endclusterpicture\end{minipage}}

\title{Galois representations of superelliptic curves II}
\newcommand{\new}{\mathrm{new}}

\author[E. Lorenzo Garc\'ia]{Elisa Lorenzo Garc\'ia}
\address{Elisa Lorenzo Garc\'ia, Aix-Marseille Univ, CNRS, I2M, Marseille, France}
\curraddr{}
\email{elisa.lorenzo-garcia@univ-amu.fr }
\urladdr{\url{https://sites.google.com/site/elisalorenzo}}

\author{Ariel Pacetti}
\address{Ariel Pacetti, Center for Research and Development in Mathematics and Applications (CIDMA),
	Department of Mathematics, University of Aveiro, 3810-193 Aveiro, Portugal}
\email{apacetti@ua.pt}
\urladdr{\url{https://sweet.ua.pt/apacetti/}}

\begin{document}


\begin{abstract}
  Let $K$ be a discretely valued field with residue field $k$ of
  characteristic $p$, and let $\C:y^n=f(x)$ be a superelliptic curve
  over $K$ with $p \nmid n$. If the group $\mubb_n$ of $n$-th roots of
  unity belongs to $K$, one decompose the de Rham cohomology into
  $\chi$-isotypical components $\HH^{1}_\chi(\C,K)$, where $\chi$ runs
  over characters of $\mubb_n$. In the present article we give an
  explicit description for the action of the inertia group of $K$ on
  the $\ell$-adic Tate module
  $\HH^{1}_{\text{\'et},\chi}(\C_{\overline{K}},\QQ_\ell)$ in terms of
  the cluster picture of the roots of $f$. This gives a nice conductor
  formula. As applications we compute the action of tame inertia at
  the boundary of the Deligne--Mostow (Lauricella) families.
\end{abstract}

\maketitle

\section{Introduction}

Galois representations play a crucial role in different aspects of
modern number theory. The main source of Galois representations are
the geometric ones, namely the ones obtained by looking at the étale
cohomology of varieties; the case of curves being the
easiest one. If the curve has bad reduction at the prime $p$, a
challenging problem is to describe the image of inertia at $p$ in the
$\ell$-adic representation (for $\ell\neq p$).

There have been important results in this direction in recent
years, especially in the articles  \cite{DDMM19} and \cite{DDMM23}
(hyperelliptic curves) and \cite{DokModels} (general plane curves) by Dokchitser-Dokchitser. In that theory the \emph{cluster picture}
of the roots, a purely combinatorial object, is what governs the
semistable model, the action of the Galois group and the conductor.

Let $\mathcal{O}$ be a Henselian discrete valuation ring, let $\pi$ be
a local uniformizer, let $K$ be its field of fractions and let $k$ be
its residue field. A \textit{superelliptic} curve is a non-singular
curve obtained as a cyclic Galois cover of $\mathbb{P}^1$, namely it
is given by the normalisation of a curve of the form
\begin{equation}
  \label{eq:superelliptic}
\C : y^n = f(x),
\end{equation}
where $f(x)\in\mathcal{O}[x]$. In this article we will assume that
$\Char(k)\nmid n$ and that $f(x)$ has its roots in $K$. The semistable
reduction of tame cyclic covers of the projective line is well
understood: the algorithm we follow goes back to Wewers \cite{Wewers}
and Bouw--Wewers \cite{BW} (see also \cite{BDW23}), the combinatorics
of the special fiber in terms of the tree of the roots of $f$ appears
in Helminck \cite{Helminck}, and the superelliptic case was worked out
by the second author and Villanueva \cite{PV23}. Suppose that $K$
contains the group $\mubb_n$ of $n$-th roots of unity as well as the
roots of $f(x)$.  Then $\mubb_n$ acts on the superelliptic curve $\C$
by
\[\zeta\cdot (x,y)=(x,\zeta y).
\]
Let $\Cnsp$ denote the desingularization of $\C$. The action induces
a decomposition of the de Rham cohomology
$\HH^1(\Cnsp,K):=\HH^1(\Cnsp,\QQ)\otimes_\QQ K$ 
\begin{equation}
  \label{eq:deRham-decomposition}
  \HH^1(\Cnsp,K) = 
\bigoplus_{\chi}\HH^1_{\chi}(\Cnsp,K),  
\end{equation}
where the sum ranges over characters of $\mubb_n$ and where
$H^1_{\chi}(\Cnsp,K)$ denotes the $\chi$-eigenspace.

For each proper divisor $d \mid n$ the curve $\C^{(d)}: y^d=f(x)$
contributes to an \emph{old} part in $\Jac(\C)$. A complement to all
old parts is the \emph{new} part $\Jac(\C)^{\new}$.  In the \'etale
analogue of~(\ref{eq:deRham-decomposition}), the sum over characters
of exact order $n$ is precisely the dual of the Galois representation
attached to the Tate module of $\Jac(\C)^{\new}$.

The purpose of this article is to explain how the stable reduction can
be used to describe the action of the inertia group on the
decomposition~(\ref{eq:deRham-decomposition}).  Besides the classical
case of a $p$-adic field, we have in mind the case in which
$\mathcal{O}=k[t]_{(t)}$ (or its completion $k[[t]]$) is the local
ring of $\mathbb{P}^1_k$ at the origin.

\subsection*{Statement of the main results}

Let $\R$ denote the set of roots of $f$ in $\overline{K}$, let $a_\alpha$
denote the multiplicity of $\alpha \in \R$ and let $D$ be the support of the
ramification divisor of the cover $\C \to \PP^1$ (so $D = \R$ or
$D = \R \cup \{\infty\}$, see \S\ref{section:superelliptic}). Following
\cite{DDMM19}, a \emph{cluster} is a subset of $D$ cut out by a disc,
and the set of clusters carries a natural tree structure. Every
special point $\tau$ of a component $\Xb_\s$ of the stable marked
model of $(\PP^1,D)$ gets a \emph{label} $e_\tau \in \ZZ/n$ (the total
multiplicity of the points of $D$ lying beyond $\tau$), and we set
\[
  d_\s := \gcd(n, e_\tau : \tau \in \Xb_\s), \qquad r_\tau := \gcd(n,e_\tau).
\]
Our first result (Theorem~\ref{thm:components} and
Theorem~\ref{thm:inertia}) describes the special fiber
$\Yb$ of the semistable model of $\C$ together with the
action of the Galois group: over the component $\Xb_\s$ there are
exactly $d_\s$ components of $\Yb$, each of them a cyclic cover of
$\PP^1_k$ of degree $n/d_\s$ with explicit equation; over a singular
point $\tau$ of $\Xb$ there are exactly $r_\tau$ singular points of
$\Yb$; and, after the base change to $L:=K(\pi^{1/n})$, the inertia
group $I_L$ acts \emph{trivially} on $\Yb$, while $\Gal_K$ acts on the
part of $\Yb$ lying over $\Xb_\s$ through the twist by the cocycle
$\sigma \mapsto \eta(\sigma)^{\nu_\s}\in \mubb_n$, where $\eta$ is the
Kummer character of $\Gal(K(\pi^{1/n})/K)$ and
\begin{equation}
  \label{eq:nu-intro}
  \nu_\s = v(c)+\mu(\s)\sum_{\alpha \in \s}a_\alpha + \sum_{\alpha
    \notin \s}a_\alpha v(\alpha-\alpha_0)
\end{equation}
is an explicit quantity attached to the cluster $\s$ (here $\mu(\s)$
is the depth of $\s$, $c$ is the leading coefficient of $f$ and
$\alpha_0$ is any root in $\s$). In other words, the whole ramification
of the representation is concentrated in the finitely many rational
numbers $\nu_\s/n$.

Combining this with the exact sequence computing the cohomology of the
dual graph $\Upsilon$ of $\Yb$ we obtain a clean description of the
new part. For a singular point $\tau$ (respectively a cluster $\s$) we
let $\psi_{z_\tau}$ (respectively $\psi_{w_\s}$) be the Kummer
character attached to the class of the $\mubb_{r_\tau}$-torsor of the
points of $\Yb$ above $\tau$ (respectively of the
$\mubb_{d_\s}$-torsor of the components above $\Xb_\s$), as in
Definition~\ref{def:kummer-characters} and (\ref{eq:w-z}).

\begin{theorem*}[Theorem~\ref{thm:main-new} and
  Corollary~\ref{cor:new-part}]
  Let $\ell \neq \Char(k)$ be a prime such that $\zeta_n \in \QQ_\ell$
  and let $\chi \in \widehat{\mubb_n}$ be a character of order
  $n$. Then there is an exact sequence of $\QQ_\ell[\Gal_K]$-modules
  \[
    0 \to \HH^1(\Upsilon)^{\chi}\to \bigoplus_{\tau\,:\,
      r_\tau=n}\chi\psi_{z_\tau}\to \bigoplus_{\s\,:\,
      d_\s=n}\chi\psi_{w_\s}\to 0
  \]
  and an isomorphism of $\QQ_\ell[\Gal_K]$-modules
  \[
    \HH^{1}_{\text{\'et},\chi}(\C_{\overline{K}},\QQ_\ell) \simeq
    \bigoplus_{\s \in
      \Cl(\R)}\HH^{1}_{\text{\'et},\chi}\big(\overline{Z}_\s,\QQ_\ell\big)\otimes
    \chi\eta^{\nu_\s}     \ \oplus\ \Big(\HH^1(\Upsilon)^{\chi}\otimes \Sp_2\Big),
  \]
  where $\overline{Z}_\s$ denotes the part of the special fiber lying
  above $\Xb_\s$, an explicit superelliptic curve over $k$, and where
  $\Sp_2$ is the special representation.
\end{theorem*}
Here the first summand is the abelian contribution while the second
one is the toric contribution. In particular the
dimension of the new toric part equals
\[
  \varphi(n)\cdot\big(\#\{\tau \,:\, n \mid e_\tau\} - \#\{\s \,:\, d_\s=n\}\big),
\]
a formula which is straightforward to evaluate on any given cluster
picture; for instance, when every component of $\Xb$ carries a marked
point, the new part of $\Jac(\C)$ has potentially good reduction if
and only if $n \nmid |\s|$ for every proper cluster
$\s \subsetneq \R$.

Section \ref{section:DM} deals with the Deligne--Mostow (or
Lauricella) families $y^n=\prod_{i=1}^{r+2}(x-z_i)^{A_i}$ of (\ref{eq:DM-family}) and computes
the local monodromy at the boundary of $\mathcal{M}_{0,r+3}$. We treat
in turn the divisor along which a single group of points collides
(\S\ref{subsection:single}), the deepest degeneration that one
parameter can produce, in which the colliding points keep colliding
among themselves at faster and faster rates
(\S\ref{subsection:chain}), and the first case in which the base is a
surface, namely when $r=2$ (\S\ref{subsection:r2}). For
$n=3$ and $r=2$ one recovers in this way the degenerations of Picard's
family $y^3=x(x-1)(x-z_1)(x-z_2)$ of \cite{Picard}. For $r=1$ this is
the computation by the authors in the appendix of \cite{GPRV}, which
is thus generalized to an arbitrary number of points.

An interactive implementation of the results is available at the first author’s website 

\url{https://sites.google.com/site/elisalorenzo/home/publications}.

\subsection*{Notation} 
The reader who wishes to go directly to the statements may use the 
  table below as a
  dictionary: all the notation occurring in the theorems is collected
  there, together with a pointer to the place where it is defined, so
  that none of the preceding text is needed in order to read them.

\begin{table}[H]
  \centering
  {\small
  \begin{tabular}{@{}ll l@{}}
    \hline
    \multicolumn{3}{@{}l}{\emph{The curve}}\\
    $y^n=f(x)=c\prod_{\alpha\in\R}(x-\alpha)^{a_\alpha}$ & the
    superelliptic curve $\C$ & (\ref{eq:superelliptic})\\
    $\R$, $a_\alpha$, $c$ & roots of $f$, multiplicities, leading
    coefficient & \S\ref{section:superelliptic}\\
    $D$, $a_\infty$ & support of the ramification divisor, its
    multiplicity at $\infty$ & (\ref{eq:D})\\[2pt]
    \hline
    \multicolumn{3}{@{}l}{\emph{The cluster picture}}\\
    $\s$, $\Cl(\R)$ & a cluster (a subset of $D$ cut out by a disc),
    the set of clusters & \S\ref{section:superelliptic}\\
    $\s'<\s$, $\mu(\s)$ & $\s'$ is a child of $\s$; the depth of $\s$
    & \S\ref{section:superelliptic}\\
    $|\s|=\sum_{\alpha\in\s}a_\alpha$ & the size of $\s$ &
    (\ref{eq:size})\\
    $\alpha_0$ & any chosen root of $\s$ &
    Definition~\ref{def:nu-u}\\[2pt]
    \hline
    \multicolumn{3}{@{}l}{\emph{The stable model of $(\PP^1,D)$}}\\
    $\Xb_\s$ & the component attached to the cluster $\s$ &
    Definition~\ref{def:decorated}\\
    $\tau$, $e_\tau$ & a special point of $\Xb_\s$ and its label in
    $\ZZ/n$ & (\ref{eq:label-node})\\
    $\gamma_{\s'}$ & the coordinate on $\Xb_\s$ of the child $\s'$ &
    (\ref{eq:gamma})\\
    $d_\s=\gcd(n,e_\tau:\tau\in\Xb_\s)$ & number of components of
    $\Yb$ above $\Xb_\s$ & (\ref{eq:d-s})\\
    $r_\tau=\gcd(n,e_\tau)$ & number of points of $\Yb$ above $\tau$ &
    (\ref{eq:defis})\\
    $g_\tau$, $\lambda_\tau$ & $\gcd(d_{\s_1},d_{\s_2})$ and
    $\lcm(d_{\s_1},d_{\s_2})$ at a node & (\ref{eq:defis})\\[2pt]
    \hline
    \multicolumn{3}{@{}l}{\emph{The stable model of $\C$ and the
    Galois action}}\\
    $\nu_\s$, $u_\s$ & the valuation and the unit attached to $\s$ &
    Definition~\ref{def:nu-u}, (\ref{eq:nu})\\
    $\overline{Z}_\s$ & the part of $\Yb$ above $\Xb_\s$, a
    superelliptic curve over $k$ & (\ref{eq:Z-s})\\
    $\Yb_{\s,i}$ & its $d_\s$ irreducible components &
    (\ref{eq:Y-s-i})\\
    $c_\tau$ & the unit attached to a node & (\ref{eq:c-tau})\\
    $\Upsilon$ & the dual graph of $\Yb$ &
    (\ref{eq:betti})\\
    $\eta$ & the Kummer character of $\Gal(K(\pi^{1/n})/K)$ &
    Definition~\ref{def:kummer-characters}\\
    $\psi_{z_\tau}$, $\psi_{w_\s}$ & the Kummer characters of the
    torsors at $\tau$ and over $\Xb_\s$ & (\ref{eq:w-z})\\
    $\chi_j$, $\Sp_2$ & the character $\zeta\mapsto\zeta^j$ of
    $\mubb_n$; the special representation & \S\ref{section:galois}\\
    \hline
  \end{tabular}}
  \label{tab:notation}
\end{table}

\subsection*{Acknowledgements}  Elisa
Lorenzo Garc\'ia was partially supported by the French National Research Agency (ANR) under the ``France 2030'' program (ANR-15-IDEX-02), within the LabEx PERSYVAL (ANR-11-LABX-0025-01) - AVANTI. The second author is supported by  CIDMA (\url{https://ror.org/05pm2mw36}) under the Portuguese Foundation for Science and Technology (FCT, \url{https://ror.org/00snfqn58}), Grants UID/04106/2025 (\url{https://doi.org/10.54499/UID/04106/2025}) and UID/PRR/04106/2025 (\url{https://doi.org/10.54499/UID/PRR/04106/2025}).

\subsection*{Use of AI tools.}  During the preparation of this
manuscript, the authors used Claude (Anthropic) to assist with language
editing and restructuring of explanatory passages, particularly for the presentation of Theorem \ref{thm:main-new}.  All
AI-assisted output was reviewed, edited, and independently checked by the
authors.  The authors take full responsibility for the mathematical content,
proofs, computations, and conclusions of the article. 


\section{Stable reduction of superelliptic curves}
\label{section:superelliptic}
We recall some results by Bouw-Wewers \cite{BW} with the language of
\cite[Sec. 2.2]{BCKLS20}, made effective as in \cite{PV23}.
Keeping the notation of the introduction, $K$ is a Henselian
discretely valued field, $\O$ its ring of integers and $k$ its residue
field, of characteristic $p \geq 0$.

Let $Y$ be a smooth projective absolutely irreducible curve over
  $K$. 

\begin{definition}
  A \emph{model} of $Y$ is a flat proper normal $\O$-scheme $\Y$ such
  that $\Y\otimes_\O K \simeq Y$. Let $\Yb$ denote its special
  fiber. The curve $Y$ has \emph{good reduction} if there exists a model
  with $\Yb$ smooth; \emph{potentially good reduction} if it has good
  reduction after a finite extension of $K$; and \emph{semistable
    reduction} if there is a model whose special fiber is reduced with
  at worst ordinary double points as singularities.
\end{definition}

The Stable Reduction Theorem of Deligne--Mumford \cite{DM} states
that every curve~$\C$ of genus $g(\C)\geq 2$ admits a semistable model
after replacing $K$ by a finite extension, if necessary. Moreover,
there exists a unique minimal semistable model $\Yst$,
which is called the \emph{stable model} of~$Y$. Its special fiber
$\Yb$ is characterized by the property that each irreducible component
of genus~$0$ intersects the rest of $\Yb$ in at least three
points. Every semistable model $\mathcal{Y}$ admits a surjective map
$\mathcal{Y}\to \Yst$, which contracts the
``superfluous'' irreducible components of genus $0$ of the special
fiber and is an isomorphism on the generic fiber.

Let $\Aut_K(\C)$ denote the group of automorphisms of the variety $\C$
defined over $K$.  Let $G<\Aut(\C)$. Then $\varphi:\C\rightarrow X:=\C/G$
is a $G$-Galois cover of smooth curves.

Let $D\subset X$ be the
branch locus of $\varphi$, which we assume to be defined over $K$. The
branch locus gives a marking on $X$. A \emph{semistable
  $\mathcal{O}$-model} $(\mathcal{X}, \mathcal{D})$ of the marked
curve $(X,D)$ is a semistable model $\mathcal{X}$ of $X$ over
$\mathcal{O}$, together with a relative divisor
$\mathcal{D}\to \Spec(\O)$ with $D = \mathcal{D}\otimes_{\O} K$. Here
$\mathcal{D}$ is the union of disjoint sections
$s_1, \ldots, s_r:\Spec(\O)\to \mathcal{X}^{\rm sm}$ into the smooth
locus of $\mathcal{X}$.

 The following result, stated as in \cite[Prop. 1]{BCKLS20}, is a version of the Stable Reduction Theorem for
 covers. It follows immediately from \cite[Prop.~3.2]{BW}. 

\begin{proposition}
Let $\varphi:Y\to X\simeq \PP^1_K$ be a $G$-Galois cover over $K$ such that
the branch points of $\varphi$ are $K$-rational, the number of branch
points is greater than or equal to $3$, and the residue
characteristic of $K$ does not divide the order of $G$.
\begin{enumerate}
\item There exists a unique minimal semistable model  $(\mathcal{X}, \mathcal{D})$ of the marked curve $(X,D)$.
\item The special fiber $\overline{X}$ of $\mathcal{X}$ is a tree of projective lines. Every irreducible component $\Xb_i$ of $\Xb$ contains at least three points which are either  singular points of $\Xb$ or belong to the support of $\D$.
\end{enumerate}
\end{proposition}

We call $(\X,\mathcal{D})$ the \emph{stably marked model} of $(X,D)$,
and we call the points of $\Xb$ which are either singular or lie in
$\overline{\mathcal{D}}$ the \emph{special points} of $\Xb$. The
normalization $\Y$ of $\X$ in the function field $K(\C)$ is a model of
$\C$; after replacing $K$ by a finite extension we may assume
that its special fiber $\Yb$ is reduced.

\begin{definition}\label{def:adm}
An \emph{admissible cover} is a $G$-Galois cover $\overline{\varphi}: \Yb\to
 \Xb$ between projective semistable irreducible curves over an
 algebraically closed field such that:
\begin{enumerate}
\item  The singular points of $\Yb$ map to the singular points of $\Xb$.
\item  For every singular point $\tau\in \Yb$ the inertia group of $\tau$ acts on the two branches of $\Yb$ via characters that are inverse to each other.
\end{enumerate}
\end{definition}

We refer to \cite[Section 5]{RW} or \cite{Wewers} for more details on
admissible covers and their deformation.

\begin{proposition}\label{prop:stablymarked2} In the previous hypothesis
\begin{enumerate}
\item  The model $\mathcal{Y}$ of $Y$ is semistable.
\item The map $\varphi$ extends to a finite flat map 
$\varphi:\mathcal{Y}\to\mathcal{X}$ over $\O$.
\item The special fiber $\overline{\varphi}:\Yb\to \Xb$ of $\varphi:\mathcal{Y}\rightarrow\mathcal{X}$ is an admissible cover (Def.~\ref{def:adm}).
\item Every admissible $G$-Galois cover $\overline{\varphi}:\Yb\to \Xb$ over $k$ occurs via this construction.
\end{enumerate}
\end{proposition}

\begin{proof}  Statements (1) and (2) follow from \cite[Theorem 3.4]{BW}.
Statements (3) and (4) are proved in \cite{Wewers}. Here we use that
the residue characteristic of $K$ does not divide the cardinality of the
Galois group.
\end{proof}

The special fiber $\overline{\varphi}:\Yb\to \Xb$ of the map
$\varphi:\mathcal{Y}\to \mathcal{X}$ from
Proposition~\ref{prop:stablymarked2}.(2) is called the \emph{stable
reduction} of $\varphi$.  We stress that, in contrast with the stable model of
$Y$, the model $\Y$ constructed in this way need not be minimal: some
of its components may be contracted in $\Yst$. This is harmless for
our purposes, since the contracted components are of genus $0$ and do
not contribute to the Jacobian.

\subsection{Combinatorial description of the stable reduction}
Let us consider now the particular case of cyclic Galois covers of
$\mathbb{P}^1$, namely, the case of superelliptic curves. Let
\begin{equation}
  \label{eq:superelliptic}
Y:\,y^n=f(x)=c\prod_{\alpha\in \R}(x-\alpha)^{a_\alpha},
\end{equation}
where $\R$ denotes the set of roots of $f(x)$, where $a_\alpha$ is the
multiplicity of $\alpha$ and where $c$ is the leading coefficient of
$f$.  After a simple change of variables we may and do assume that
$0 < a_\alpha < n$ for every $\alpha \in \R$. For the rest of the
article we impose the following conditions on $f$ and $n$.

\begin{assumption}
  \label{ass:main}
The curve $\C$ satisfies:
  \begin{enumerate}
  \item $\gcd(n,a_\alpha \; : \; \alpha \in \R)=1$; equivalently, $Y$ is
    absolutely irreducible.
  \item $p \nmid n$ and $\mubb_n \subset K$.
  \item The roots of $f$ belong to $K$.
  \item $\# D \ge 3$, as otherwise the curve has genus $0$.
  \end{enumerate}
\end{assumption}
The group $G:=\mubb_n$ is contained in $\Aut(\C)$   and its quotient
$X:=Y/G$ is isomorphic to the projective line $\mathbb{P}^1$ via the
map $\varphi(x,y)=x$.  Its \emph{ramification divisor} is the reduced
divisor supported on
\begin{equation}
  \label{eq:D}
  D=
  \begin{cases}
    \R & \text{ if } \sum_{\alpha \in \R}a_\alpha \equiv 0 \bmod n,\\
    \R \cup \{\infty\} & \text{ otherwise.}
  \end{cases}
\end{equation}
In the second case we set
$a_\infty := n\left\lceil \frac{\sum_{\alpha\in
      \R}a_\alpha}{n}\right\rceil-\sum_{\alpha\in \R}a_\alpha$, so
that $0<a_\infty<n$ and
\begin{equation}
  \label{eq:sum-zero}
  \sum_{\alpha \in D}a_\alpha \equiv 0 \pmod n.
\end{equation}
The datum of the pair $(D,(a_\alpha)_{\alpha \in D})$ determines the
cover $\varphi$ up to a twist by an element of $K^\times/(K^\times)^n$
(namely, up to the class of $c$), and the local monodromy of
$\varphi$ at $\alpha$ equals $a_\alpha$ (see \cite[III.4]{Miranda}).

  The genus of $\C$ is given by
  \begin{equation}
    \label{eq:genus}
    \genus(\C)=1-n+\frac{1}{2}\sum_{\alpha \in D}\big(n-\gcd(n,a_\alpha)\big),
  \end{equation}
 see for instance \cite[Theorem 4.1]{MR2005278}.

To ease notation, let $\widehat{\mubb_n}$ denote the group of characters on $\mubb_n$.
\begin{lemma}
  Let $\chi \in \widehat{\mubb_n}$ be a character of order $n$. Then
  \[
    \dim \HH^1_\chi(\Cnsp,K) = \# D -2.
  \]
  Then $\Jac(\C)^{\new}$ has dimension $\frac{(\# D-2)\varphi(n)}{2}$.
  \label{lemma:dimension}
\end{lemma}
\begin{proof}
  We compute with singular cohomology. Let $\mathcal{L}$ be the rank
  one local system on $U:=\PP^1 \smallsetminus D$ attached to the
  composition of $\chi$ with the monodromy representation
  $\pi_1(U) \to \mubb_n$ of $\varphi$; its local monodromy at
  $\alpha \in D$ is $\chi(\zeta_n)^{a_\alpha} \neq 1$. Then
  $\HH_{\chi}(\Cnsp,K)=\HH^1(U,\mathcal{L})$. Since
  $\mathcal{L}$ is a non-trivial rank one local system on the affine
  curve $U$,
  $\HH^0(U,\mathcal{L})=\HH^2(U,\mathcal{L})=0$ and therefore
  \[
    \dim \HH^1(U,\mathcal{L})=-\chi_{\text{top}}(U)=\#D-2. \qedhere
  \]
\end{proof}
The combinatorics of a supereliptic curve is encoded in the following
datum.
\begin{definition}
  \label{def:decorated}
  A \emph{decorated graph} over $k$ is a pair $(\Xb,\D)$, where
  \begin{enumerate}
  \item $\Xb$ is a semistable curve of genus $0$ over $k$, i.e. a tree
    of projective lines;
  \item $\D \subset \Xb^{\rm sm}$ is a finite set of smooth
    $k$-rational points, the \emph{marked points};
  \item every irreducible component of $\Xb$ contains at least three
    special points (i.e. points that are either in $\D$ or singular in
    $\Xb$);
  \item every special point $\tau$ of $\Xb$ is labelled by an element
    $e_\tau \in \ZZ/n$ in such a way that, for every irreducible
    component $\Xb_i$ of $\Xb$,
    \begin{equation}
      \label{eq:labels-sum}
      \sum_{\tau \in \Xb_i}e_\tau \equiv 0 \bmod n,
    \end{equation}
    and such that $\gcd(n,e_\tau \; : \; \tau \in \D)=1$.
  \end{enumerate}
\end{definition}

The label $e_\tau$ of a marked point $\tau\in\D$ records the local
monodromy $(1 2 \ldots n)^{e_\tau}$ of the cover
$\overline{\varphi}:\Yb\rightarrow\Xb$ at $\tau$ (see \cite[III.4]{Miranda}), which
justifies (\ref{eq:labels-sum}).

\begin{lemma}
  \label{lemma:labelling}
  Let $\Xb$ be a tree of projective lines and let the marked points of
  $\D$ be labelled by elements of $\ZZ/n$ whose sum is $0$. Then there
  is a unique way of labelling the singular points of $\Xb$ by
  elements of $\ZZ/n$, one for each of the two branches at the
  singular point and opposite to each other, in such a way that
  (\ref{eq:labels-sum}) holds on every irreducible component of
  $\Xb$. Explicitly, if $\tau$ is a singular point of $\Xb$ lying on
  the component $\Xb_i$, and if $\Xb_\tau^+$ denotes the union of the
  connected components of $\Xb \smallsetminus \{\tau\}$ not containing
  $\Xb_i$, then
  \begin{equation}
    \label{eq:label-node}
    e_\tau = \sum_{t \in \D \cap \Xb_\tau^+}e_t.
  \end{equation}
\end{lemma}

\begin{proof}
  Removing the singular point $\tau$ disconnects the tree $\Xb$ in
  exactly two pieces; formula (\ref{eq:label-node}) is therefore
  well-posed, and it clearly satisfies the required opposition
  property, since the sum of all the labels of $\D$ is $0$. That
  (\ref{eq:labels-sum}) holds on $\Xb_i$ follows because every point
  of $\D$ lies beyond exactly one special point of $\Xb_i$.
  Uniqueness follows from the fact that $\Xb$ is a tree, by
  induction on the number of components: the label at a singular point
  lying on a leaf of the tree is forced by (\ref{eq:labels-sum}), and
  one concludes by removing the leaf.
\end{proof}

The decorated graph of the stable reduction of $\varphi$ is read off
from the \emph{cluster picture} of $f$, in the sense of
\cite{DDMM19},\cite{DDMM23},\cite{usersguide} and \cite{PV23}, which
we now recall.

\begin{definition}
  A \emph{cluster} is a non-empty subset of $D$ of the form
  $\s=D(z,d)\cap D$, where $D(z,d)=\{x \in \overline{K}: v(x-z)\geq
  d\}$ for some $z \in \overline{K}$ and $d \in \QQ$. A cluster is
  \emph{proper} if it has more than one element. The \emph{depth} of a
  proper cluster $\s$ is
  $\mu(\s):=\min\{v(z-t)\;:\; z,t \in \s\}$.
\end{definition}

We denote by $\Cl(\R)$ the set of proper clusters of $D$. A cluster
$\s'$ is a \emph{child} of $\s$ if $\s'\subsetneq \s$ and $\s'$ is
maximal with this property; in that case $\s$ is the \emph{parent} of
$\s'$ and we write $\s' < \s$. Every cluster except $D$ has a unique
parent, and every proper cluster has at least two children; this makes
$\Cl(\R)$ into a tree. Following \cite{DDMM19} we write
\begin{equation}
  \label{eq:size}
  |\s| := \sum_{\alpha \in \s}a_\alpha \in \ZZ
\end{equation}
for the \emph{size} of $\s$, that is, for the number of elements of
$D$ contained in $\s$ counted with multiplicity.

\begin{proposition}
  \label{prop:clusters-components}
  The irreducible components of $\Xb$ are in bijection with the
  elements of $\Cl(\R)$, with the possible exception of $D$ itself
  when $D$ has exactly two children and $\infty \notin D$; two
  components $\Xb_{\s_1}$ and $\Xb_{\s_2}$ meet if and only if $\s_1$
  is a child of $\s_2$ or vice versa. The special points of
  $\Xb_\s$ are in bijection with the children of $\s$, together with
  one extra point $\tau_\s^+$ corresponding to the parent of $\s$ (to
  $\infty$ if $\s=\R$). \end{proposition}
\begin{proof}
  See \cite{DDMM23} and \cite[Thm. 3.6]{PV23}.
\end{proof}
We will systematically identify a child $\s'$ of $\s$ with the
corresponding special point of $\Xb_\s$; under this identification
singleton children correspond to marked points, proper children
correspond to singular points, and Lemma~\ref{lemma:labelling} gives
\begin{equation}
  \label{eq:labels-clusters}
  e_{\s'}=|\s'| \bmod n \qquad \text{ and }\qquad e_{\tau_\s^+}=-|\s|
  \bmod n .
\end{equation}
In particular, if $\s = \R$ then $e_{\tau^+_\R}=-|\R| \equiv a_\infty$,
consistently with (\ref{eq:D}).

\begin{remark}
  \label{rem:exceptional-component}
  In the exceptional case of Proposition~\ref{prop:clusters-components},
  the component $\Xb_\R$ carries only two special points and is
  therefore contracted in the stable marked model. All the statements
  below remain valid if one keeps this component (working with a
  semistable, non-necessarily stable, marked model): keeping it adds
  one vertex and one edge to the tree, and the extra component of
  $\Yb$ is a union of $d_\R$ curves of genus $0$, which changes
  neither the dual graph cohomology nor the abelian part. To avoid
  case distinctions we shall allow this component.
\end{remark}

Recall the following desingularization lemmas of \cite[\S 3.1.1, \S
3.1.2]{MR2005278}.

\begin{lemma}
  \label{lemma:desing-1}
  Let $F(x) = x^a g(x)$ with $g(0) \neq 0$, and let $d = \gcd(a,n)$.
  Then the normalization of the curve $y^n = F(x)$ over the point
  $(0,0)$ consists of $d$ points, which are defined over the field
  generated by a $d$-th root of $g(0)$ and are permuted simply
  transitively by $\mubb_d$.
\end{lemma}

\begin{lemma}
  \label{lemma:desing-2}
  Let $F(x)$ be a polynomial of degree $m$ with leading coefficient
  $c$, and let $t=\gcd(m,n)$. Then the normalization of the curve
  $y^n=F(x)$ over the point at infinity consists of $t$ points, which
  are defined over the field generated by a $t$-th root of $c$ and are
  permuted simply transitively by $\mubb_t$.
\end{lemma}

\subsection{The special fiber}
\label{section:special-fiber}
Fix a proper cluster $\s$, a root $\alpha_0 \in \s$ and write
$\mu=\mu(\s)$ for the depth of $\s$. The component $\Xb_\s$ is the
reduction of the standard coordinate
\begin{equation}
  \label{eq:chart}
  x_\s := \frac{x-\alpha_0}{\pi^{\mu}}
\end{equation}
on $\X$; the special points of $\Xb_\s$ are the reductions of the
points $x_\s = \gamma_{\s'}$, where
\begin{equation}
  \label{eq:gamma}
  \gamma_{\s'} := \overline{\left(\frac{\alpha-\alpha_0}{\pi^{\mu}}\right)}
  \in k \qquad (\alpha \in \s' \text{ arbitrary}),
\end{equation}
for $\s'$ running through the children of $\s$, together with
$x_\s=\infty$, which corresponds to the parent of $\s$ (to $\infty$ if
$\s=\R$). The following result is easy to verify.

\begin{lemma}
  \label{lemma:gamma-well-defined}
  The element $\gamma_{\s'}$ does not depend on the choice of
  $\alpha \in \s'$, and $\gamma_{\s'}\neq \gamma_{\s''}$ for
  $\s'\neq \s''$ children of $\s$.
\end{lemma}

\begin{definition}
  \label{def:nu-u}
  Let $\s \in \Cl(\R)$ and let $\alpha_0 \in \s$. We set
  \begin{equation}
    \label{eq:nu}
    \nu_\s := v(c)+\mu(\s)\,|\s| + \sum_{\alpha \notin
      \s}a_\alpha\, v(\alpha_0-\alpha) \ \in \ZZ,
  \end{equation}
  \begin{equation}
    \label{eq:u}
    u_\s := \overline{\left(c\,\pi^{-v(c)}\prod_{\alpha \notin
          \s}\left(\frac{\alpha_0-\alpha}{\pi^{v(\alpha_0-\alpha)}}\right)^{a_\alpha}\right)}
    \ \in k^\times .
  \end{equation}
\end{definition}

Neither $\nu_\s$ nor $u_\s$ depends on the choice of
$\alpha_0 \in \s$.  Let $L=K(\pi^{1/n})$ and let
$y_\s:= \pi^{-\nu_\s/n}y$.

\begin{theorem}
  \label{thm:components}
  Let $\s \in \Cl(\R)$, let $\tau$ run through the special points of
  $\Xb_\s$, let $e_\tau \in \ZZ/n$ be their labels as in
  $(\ref{eq:labels-clusters})$, let $r_\s$ be their number and set
  \begin{equation}
    \label{eq:d-s}
    d_\s := \gcd(n, e_\tau \; : \; \tau \in \Xb_\s)=\gcd\big(n,|\s'|
    \; : \; \s' < \s\big).
  \end{equation}
  Over $L$
  \begin{enumerate}
  \item The inverse image of $\Xb_\s$ in $\Yb$ is the curve
    \begin{equation}
      \label{eq:Z-s}
      \overline{Z}_\s: \quad y_\s^{\,n}=u_\s\prod_{\s'<\s}(x_\s-\gamma_{\s'})^{e_{\s'}}.
    \end{equation}
  \item $\overline{Z}_\s$ has exactly $d_\s$ irreducible components,
    namely
    \begin{equation}
      \label{eq:Y-s-i}
      \Yb_{\s,i}: \quad
      y_\s^{\,n/d_\s}=\zeta_{d_\s}^{\,i}\,\rho_\s\prod_{\s'<\s}(x_\s-\gamma_{\s'})^{e_{\s'}/d_\s},
      \qquad i \in \ZZ/d_\s,
    \end{equation}
    where $\rho_\s$ is a fixed $d_\s$-th root of $u_\s$. They are
    defined over $k(u_\s^{1/d_\s})$ and are permuted 
    transitively by $\mubb_n$.
  \item Each component $\Yb_{\s,i}$ is a superelliptic curve of
    exponent $n/d_\s$ over $k$, and
    \begin{equation}
      \label{eq:genus-component}
      \genus(\Yb_{\s,i})=1+\frac{n(r_\s-2)-\sum_{\tau \in
          \Xb_\s}\gcd(n,e_\tau)}{2\,d_\s}.
    \end{equation}
  \end{enumerate}
\end{theorem}

\begin{proof}
  The proof is similar to the one in  \cite[Propositions 4.1 and 4.3] {PV23}.
  Substituting $x=\alpha_0+\pi^{\mu}x_\s$ in (\ref{eq:superelliptic})
  and separating the roots inside and outside $\s$ we get
  \begin{equation}
    \label{eq:substitution}
    f(\alpha_0+\pi^\mu x_\s)= c\prod_{\alpha \in
      \s}\Big(\pi^{\mu}\big(x_\s-\tfrac{\alpha-\alpha_0}{\pi^{\mu}}\big)\Big)^{a_\alpha}
    \cdot \prod_{\alpha \notin \s}\Big((\alpha_0-\alpha)\big(1+
    \tfrac{\pi^{\mu}x_\s}{\alpha_0-\alpha}\big)\Big)^{a_\alpha}.
  \end{equation}
  For $\alpha \in \s$ we have $v(\alpha-\alpha_0)\geq \mu$, so
  $\frac{\alpha-\alpha_0}{\pi^\mu}\in \O$; for $\alpha \notin \s$ we
  have $v(\alpha_0-\alpha)<\mu$, so
  $\frac{\pi^{\mu}x_\s}{\alpha_0-\alpha}$ has positive valuation on
  the chart $\Spec \O[x_\s]$. Collecting the powers of $\pi$ in
  (\ref{eq:substitution}) produces exactly $\pi^{\nu_\s}$ as in
  (\ref{eq:nu}), and the remaining factor is a unit of
  $\O[x_\s]$ whose reduction is $u_\s$ as in (\ref{eq:u}).

  By Lemma~\ref{lemma:gamma-well-defined} the reduction of
  $\prod_{\alpha \in
    \s}\big(x_\s-\frac{\alpha-\alpha_0}{\pi^\mu}\big)^{a_\alpha}$
  equals $\prod_{\s'<\s}(x_\s-\gamma_{\s'})^{|\s'|}$, and replacing
  $y_\s$ by
  $y_\s\prod_{\s'<\s}(x_\s-\gamma_{\s'})^{-\lfloor |\s'|/n\rfloor}$ we
  obtain (\ref{eq:Z-s}), proving (1).

  For (2), write $e_{\s'}=d_\s\, e'_{\s'}$ and
  $G(x_\s)=\prod_{\s'<\s}(x_\s-\gamma_{\s'})^{e'_{\s'}}$, so that the
  right hand side of (\ref{eq:Z-s}) equals $u_\s G^{d_\s}$ and
  \[
    y_\s^{\,n}-u_\s G^{d_\s}=\prod_{i \in
      \ZZ/d_\s}\big(y_\s^{\,n/d_\s}-\zeta_{d_\s}^{i}\rho_\s G\big).
  \]
  Each factor defines an irreducible curve, because
  $\gcd\big(n/d_\s, e'_{\s'} \; : \; \s'<\s\big)=1$ by the definition of
  $d_\s$, and they are pairwise distinct. The automorphism
  $y_\s\mapsto \zeta_n y_\s$ maps the factor indexed by $i$ to the one
  indexed by $i+1$, since $\zeta_n^{n/d_\s}=\zeta_{d_\s}$. The
  equality $\gcd(n,e_\tau \; : \; \tau)=\gcd(n,|\s'| \; : \; \s'<\s)$ in
  (\ref{eq:d-s}) follows from $\sum_\tau e_\tau \equiv 0 \bmod n$.

  Finally, $\overline{Z}_\s \to \Xb_\s$ is a cyclic cover of degree
  $n$, tamely ramified (as $p \nmid n$), and by
  Lemma~\ref{lemma:desing-1} and Lemma~\ref{lemma:desing-2} the fiber
  above the special point $\tau$ consists of $\gcd(n,e_\tau)$ points,
  each with ramification index $n/\gcd(n,e_\tau)$; the cover is
  unramified elsewhere. Riemann--Hurwitz gives
  \[
    2\,\genus(\overline{Z}_\s)-2 = -2n+\sum_{\tau \in
      \Xb_\s}\big(n-\gcd(n,e_\tau)\big),
  \]
  and since $\overline{Z}_\s$ is the disjoint union of the $d_\s$
  isomorphic curves $\Yb_{\s,i}$, its arithmetic genus satisfies
  $2\genus(\overline{Z}_\s)-2=d_\s\big(2\genus(\Yb_{\s,i})-2\big)$,
  which gives (\ref{eq:genus-component}).
\end{proof}

\begin{remark}
  \label{rem:contracted}
  The component $\Yb_{\s,i}$ has genus $0$ exactly when
  $\sum_{\tau}\gcd(n,e_\tau)=n(r_\s-2)+2d_\s$; in that case it is
  contracted in the stable model of $Y$ if moreover it meets the rest
  of $\Yb$ in at most two points.
\end{remark}

\subsection{The singular points of $\Yb$ and the dual graph}
Let $\Xb_{\s_1}$ and $\Xb_{\s_2}$ be two components of $\Xb$
intersecting at a singular point $\tau$, and let $e_{\s_1}$ denote its
labeling. Without loss of generality, assume that $\s_1 < \s_2$.
Recall that $d_{\s_1}$ (respectively $d_{\s_2}$) denotes the number of
irreducible components on $\Yb_1$ (resp. $\Yb_2$) above $\Xb_{\s_1}$
(resp. $\Xb_{\s_2}$). Define the numbers
\begin{equation}
  \label{eq:defis}
    r_\tau := \gcd(n,e_\tau)=\gcd(n,|\s_1|), \qquad g_\tau
    :=\gcd(d_{\s_1},d_{\s_2}), \qquad \lambda_\tau :=
    \lcm(d_{\s_1},d_{\s_2}).
\end{equation}
It follows from (\ref{eq:d-s}) (and
Lemma~\ref{lemma:labelling}) that $\lambda_\tau \mid r_\tau$  and $\lambda_\tau \mid n$.

\begin{theorem}
  \label{thm:nodes}
  With the previous notation, the following hold.
  \begin{enumerate}
  \item There are exactly $r_\tau$ points of $\Yb$ above $\tau$ defined over
    $k(c_\tau^{1/r_\tau})$, where
    \begin{equation}
      \label{eq:c-tau}
      c_\tau := u_{\s_2}\prod_{\substack{\s'<\s_2\\ \s'\neq
          \s_1}}(\gamma_{\s_1}-\gamma_{\s'})^{e_{\s'}}\in k^\times.
    \end{equation}
    They are permuted transitively by $\mubb_n$.
  \item After a suitable relabelling, the component
    $\Yb_{\s_1,i}$ meets $\Yb_{\s_2,j}$ if and only if
    $i \equiv j \bmod g_\tau$, and in that case they meet at exactly
    $r_\tau/\lambda_\tau$ points.
  \end{enumerate}
\end{theorem}

\begin{proof}

  On the chart of $\Xb_{\s_2}$ the point $\tau$ is $x_{\s_2}=\gamma_{\s_1}$,
  and by (\ref{eq:Z-s}) the equation of $\overline{Z}_{\s_2}$ reads
  \[
    y^{\,n}=(x_{\s_2}-\gamma_{\s_1})^{e_{\s_1}}h(x_{\s_2}), \qquad
    h(x_{\s_2}):=u_{\s_2}\prod_{\s'\neq \s_1}(x_{\s_2}-\gamma_{\s'})^{e_{\s'}},
  \]
  with $h(\gamma_{\s_1})=c_\tau \neq 0$. Lemma~\ref{lemma:desing-1}
  gives the first assertion, the $\mubb_{r_\tau}$-action being the one
  induced by $\mubb_n$. (Computing instead on the chart of
  $\Xb_{\s_1}$, where $\tau$ is the point at infinity, and using
  Lemma~\ref{lemma:desing-2}, one finds $\gcd(n,|\s_1|)$ points
  defined over $k(u_{\s_1}^{1/r_\tau})$; the two extensions agree,
  since the corresponding $\mubb_{r_\tau}$-torsors are inverse to each
  other, as prescribed by Definition~\ref{def:adm}.)

  For (2), the two maps sending a point of $\Yb$ above $\tau$ to the
  components of $\Yb$ through it are $\mubb_n$-equivariant, so the set
  $S \subset \ZZ/d_{\s_1}\times \ZZ/d_{\s_2}$ of pairs $(i,j)$ such
  that $\Yb_{\s_1,i}\cap \Yb_{\s_2,j}\neq \emptyset$ is the image of a
  transitive $\mubb_n$-set, hence a single orbit for the diagonal
  translation action of $\mubb_n$. The orbit of $(i,j)$ under
  $\langle (1,1)\rangle$ is $\{(i+a,j+a)\}$, which has
  $\lambda_\tau$ elements and consists of the pairs with the same
  class of $i-j$ modulo $g_\tau$; after translating the labelling of
  the $\Yb_{\s_2,j}$ we may assume that this class is $0$. By
  transitivity all the pairs in $S$ carry the same number of
  intersection points, namely $r_\tau/\#S=r_\tau/\lambda_\tau$; in
  particular $\lambda_\tau \mid r_\tau$.
\end{proof}

Consequently the points of $\Yb$ above $\tau$, together with
    the components above $\Xb_{\s_1}$ and $\Xb_{\s_2}$, form $g_\tau$
    isomorphic connected \emph{nests}, each of them a complete
    bipartite graph on $d_{\s_1}/g_\tau$ and $d_{\s_2}/g_\tau$
    vertices with all edges of multiplicity $r_\tau/\lambda_\tau$.

\begin{definition}
  The \emph{dual graph} $\Upsilon=(V,E)$ of $\Yb$ has vertex set
  $V=\{\Yb_{\s,i}\}$, the set of irreducible components of $\Yb$, and
  edge set $E=\{$singular points of $\Yb\}$, an edge joining the two
  components through the corresponding point.
\end{definition}

By Theorem~\ref{thm:components} and Theorem~\ref{thm:nodes},
\begin{equation}
  \label{eq:V-E}
  \#V = \sum_{\s \in \Cl(\R)} d_\s, \qquad \#E = \sum_{\tau}r_\tau,
\end{equation}
the last sum being over the singular points of $\Xb$, i.e. over the
edges of the cluster tree. Since $Y$ is absolutely irreducible and
$\Y$ is normal, $\Yb$ is connected, so
\begin{equation}
  \label{eq:betti}
  b_1(\Upsilon)=\dim \HH^1(\Upsilon,\ZZ)=\sum_{\tau}r_\tau-\sum_{\s}d_\s+1 .
\end{equation}

\section{The action of the Galois group}
\label{section:galois}

Let us start with the following auxiliary lemma.
\begin{lemma}
  \label{lemma:nu-congruence}
  Let $\s_1<\s_2$ be two clusters, one the child of the other. Then
  \[
    \nu_{\s_1}-\nu_{\s_2}=\big(\mu(\s_1)-\mu(\s_2)\big)\,|\s_1| .
  \]
  In particular $\nu_{\s_1}\equiv \nu_{\s_2} \bmod |\s_1|$, hence also
  modulo $d_{\s_1}$ and modulo $r_\tau=\gcd(n,|\s_1|)$, where $\tau$ is
  the singular point joining $\Xb_{\s_1}$ and $\Xb_{\s_2}$.
\end{lemma}

\begin{proof}
  Choose $\alpha_0 \in \s_1 \subset \s_2$ and use it to compute both
  $\nu_{\s_1}$ and $\nu_{\s_2}$ as in (\ref{eq:nu}). Subtracting,
  \[
    \nu_{\s_1}-\nu_{\s_2}=\mu(\s_1)|\s_1|-\mu(\s_2)|\s_2|+\sum_{\alpha
      \in \s_2\smallsetminus \s_1}a_\alpha v(\alpha_0-\alpha).
  \]
  If $\alpha \in \s_2 \smallsetminus \s_1$ then $\alpha$ and
  $\alpha_0$ lie in different children of $\s_2$, so
  $v(\alpha_0-\alpha)=\mu(\s_2)$ by the proof of
  Lemma~\ref{lemma:gamma-well-defined}, and the last sum equals
  $\mu(\s_2)(|\s_2|-|\s_1|)$. The final assertion follows because
  $d_{\s_1}$ divides $|\s_1|=\sum_{\s''<\s_1}|\s''|$ by (\ref{eq:d-s}).
\end{proof}

Recall that $L=K(\pi^{1/n})$, then Kummer theory gives a canonical isomorphism
$\Gal(L/K)\simeq \mubb_n$.

\begin{definition}
  \label{def:kummer-characters}
  For $z \in K^\times$ define the Kummer character
  $\psi_z: \Gal_K \longrightarrow \mubb_n$ of order $n$ attached to
  $z$ by
  \[
    \psi_z(\sigma)= \frac{\sigma(z^{1/n})}{z^{1/n}}.
  \]  
\end{definition}
The character depends on the class of $z$ in $K^\times/(K^\times)^n$.
It is unramified if and only if $v(z)\equiv 0 \bmod n$, and it is
trivial if and only if $z \in (K^\times)^n$. Denote by $\eta$ the
particular case $z=\pi$ (a local uniformizer), a totally ramified
character of order $n$. If $\chi \in \widehat{\mubb_n}$ we denote by
$\chi \eta$ the composition.

\begin{theorem}
  \label{thm:inertia}
  Let $\s \in \Cl(\R)$, let $\tau$ be a singular point of $\Xb$ lying
  on $\Xb_{\s_1}$ and $\Xb_{\s_2}$ with $\s_1<\s_2$. Let
  $\widetilde{u}_\s, \widetilde{c}_\tau \in \O^\times$ be lifts of
  $u_\s$ and of $c_\tau$  and
  set
  \begin{equation}
    \label{eq:w-z}
    w_\s := \pi^{\nu_\s}\widetilde{u}_\s \in
    K^\times/(K^\times)^{d_\s}, \qquad z_\tau :=
    \pi^{\nu_{\s_2}}\widetilde{c}_\tau \in K^\times/(K^\times)^{r_\tau}.
  \end{equation}
  Then:
  \begin{enumerate}
  \item The inertia subgroup $I_L \subset \Gal_L$ acts trivially on $\Yb$; in
    particular $\Gal_K$ acts on $\Yb$ and on the dual graph $\Upsilon$
    through the  quotient $\Gal(M/K)$, where
    $M=L\cdot K^{\rm unr}$.
  \item The set $V_\s$ of the $d_\s$ irreducible components of $\Yb$
    lying above $\Xb_\s$ is a $\mubb_{d_\s}$-torsor whose class in
    $\HH^1(\Gal_K,\mubb_{d_\s})=K^\times/(K^\times)^{d_\s}$ is
    $w_\s$. Equivalently, the components are defined over
    $K(w_\s^{1/d_\s})$ and $\sigma \in \Gal_K$ maps $\Yb_{\s,i}$ to
    $\Yb_{\s,i+m}$, where $\zeta_{d_\s}^m=\psi_{w_\s}(\sigma)$.
  \item The set $E_\tau$ of the $r_\tau$ singular points of $\Yb$
    lying above $\tau$ is a $\mubb_{r_\tau}$-torsor whose class in
    $K^\times/(K^\times)^{r_\tau}$ is $z_\tau$.
  \item For $\chi \in \widehat{\mubb_n}$ there is an isomorphism of
    $\QQ_\ell[\Gal_K]$-modules
    \begin{equation}
      \label{eq:component-twist}
      \HH^{1}_{\text{\'et},\chi}\big(\varphi^{-1}(\Xb_\s)_{\overline{k}},\QQ_\ell\big)
      \simeq
      \HH^{1}_{\text{\'et},\chi}\big((\overline{Z}_\s)_{\overline{k}},\QQ_\ell\big)\otimes
      \chi\eta^{\,\nu_\s},
    \end{equation}
    where on the right hand side $\overline{Z}_\s$ is regarded as a
    curve over $k$ through its equation (\ref{eq:Z-s}), so that $\Gal_K$
    acts on its cohomology through $\Gal(\overline{k}/k)$.
  \end{enumerate}
\end{theorem}

\begin{proof}
  (1) The model $\Y_{\O_L}$ is semistable by
  Proposition~\ref{prop:stablymarked2}, and $L/K$ is totally ramified, so
  the residue field of $L$ is $k$ and $I_L$ acts trivially on the
  special fiber $\Yb$ and on all the data attached to it.

  (2) By Theorem~\ref{thm:components}, in terms of the original
  coordinate $y=\pi^{\nu_\s/n}y_\s$, the component $\Yb_{\s,i}$ is
  given by the equation
  \[
    y^{\,n/d_\s}=\zeta_{d_\s}^{\,i}\,\big(\pi^{\nu_\s}
    \widetilde{u}_\s\big)^{1/d_\s}\prod_{\s'<\s}(x_\s-\gamma_{\s'})^{e_{\s'}/d_\s},
  \]
  where the various $d_\s$-th roots of $w_\s=\pi^{\nu_\s}\widetilde{u}_\s$
  are the possible values of $\pi^{\nu_\s/d_\s}\rho_\s$. (Replacing
  $\widetilde{u}_\s$ by another lift of $u_\s$ changes it by an
  element of $1+\pi\O$, which is a $d_\s$-th power because
  $p \nmid d_\s$ and $\O$ is Henselian.) Hence the components are
  permuted by $\Gal_K$ exactly as the $d_\s$-th roots of $w_\s$ are.

  (3) Same argument, but using the local equation of the singular points
  obtained in the proof of Theorem~\ref{thm:nodes}.

  (4) Over $\overline{K}$ the substitution $y=\pi^{\nu_\s/n}y_\s$
  identifies $\varphi^{-1}(\Xb_\s)$ with $\overline{Z}_\s$; this
  identification is defined over $L$ and, for $\sigma \in \Gal_K$, the
  two identifications $\sigma$-translate of each other differ by the
  automorphism of $\overline{Z}_\s$ given by
  $y_\s \mapsto \eta(\sigma)^{\nu_\s}y_\s$, i.e. by the element
  $\eta(\sigma)^{\nu_\s}\in \mubb_n$. In other words,
  $\varphi^{-1}(\Xb_\s)$ is the twist of $\overline{Z}_\s$ by the
  cocycle $\sigma \mapsto \eta(\sigma)^{\nu_\s}\in
  \mubb_n=\Aut(\overline{Z}_\s/\Xb_\s)$. Since $\mubb_n$ acts on
  $\HH^{1}_\chi$ through the character $\chi$, the
  result follows.
\end{proof}

\begin{corollary}
  \label{cor:unramified-criterion}
  \begin{enumerate}
  \item The action of $I_K$ on the dual graph $\Upsilon$ is trivial if
    and only if $r_\tau \mid \nu_{\s_2}$ for every singular point
    $\tau$ of $\Xb$, $\s_2$ being the parent cluster at $\tau$. In
    that case $I_K$ acts trivially on the set of irreducible
    components of $\Yb$ as well.
  \item The model $\Y$ over $\O_{K^{\rm unr}}$ is semistable if and
    only if $n \mid \nu_\s$ for every $\s \in \Cl(\R)$; in that case
    $Y$ has semistable reduction over $K^{\rm unr}$ and the action of
    $I_K$ on $\HH^1_{\text{\'et}}(Y_{\overline{K}},\QQ_\ell)$ is
    unipotent.
  \end{enumerate}
\end{corollary}

\begin{proof}
  By Theorem~\ref{thm:inertia}(2) and (3), the inertia group acts on
  $V_\s$ (resp. on $E_\tau$) through the restriction of
  $\psi_{w_\s}$ (resp. of $\psi_{z_\tau}$) to $I_K$, which is trivial
  if and only if $d_\s \mid v(w_\s)=\nu_\s$ (resp. if and only if
  $r_\tau \mid \nu_{\s_2}$). Now $d_\s$ divides $r_\tau$ for every
  singular point $\tau$ of $\Xb_\s$ by (\ref{eq:d-s}), so the
  condition on the edges implies the condition on the vertices, which
  gives (1). For (2), the only base change used in the proof of
  Theorem~\ref{thm:components} is the extraction of the $n$-th roots
  $\pi^{\nu_\s/n}$, which are already in $K^{\rm unr}$ exactly when
  $n \mid \nu_\s$; in that case all the twists in
  Theorem~\ref{thm:inertia}(4) are unramified and $I_K$ acts trivially
  on $\Upsilon$ by (1), because $r_\tau \mid n \mid \nu_{\s_2}$.
\end{proof}

\subsection{The cohomology of the dual graph}
\label{section:new-part}
Let $G=(V,E)$ be a connected graph.  Let $\mathscr{V}(G)$ denote the
$\QQ$-vector spaces generated by the vertices and let $\mathscr{E}(G)$
denote the space generated by oriented edges $(e,\{s,t\})$ modulo
the relation $(e,\{s,t\})+(e,\{t,s\})=0$. The boundary map
$\partial: \mathscr{E}(G)\to \mathscr{V}(G)$ defined by $(e,\{s,t\})\to t-s$,
has kernel $\HH^1(G,\QQ)$ and cokernel $\QQ$ (the graph being
connected), so that there is a short exact sequence
\begin{equation}
  \label{eq:graph-exact}
  0 \to \HH^1(G,\QQ)\to \mathscr{E}(G)\xrightarrow{\ \partial\ }
  \mathscr{V}(G)\to \QQ \to 0 .
\end{equation}
If a group $\Gamma$ acts on $G$ preserving the orientations of the
edges then (\ref{eq:graph-exact}) is an exact sequence of
$\QQ[\Gamma]$-modules. We apply this to $\Upsilon$, the dual graph of irreducible components.

Keep the notation of the previous sections. Let $F=\QQ(\zeta_n$). Fix a prime
$\ell \neq p$ and let $\lambda$ be a prime ideal of $F$ dividing
$\ell$. Denote by $F_\lambda$ the completion of $F$ at
$\lambda$. Let $\Sp_2$ denote the $F_\lambda[\Gal_K]$-module of
dimension $2$ on which $\Gal_K$ acts through the maximal pro-$\ell$
quotient of the tame inertia, a generator $g$ of it acting as
$\left(\begin{smallmatrix}1&1\\0&1\end{smallmatrix}\right)$ (the
\emph{special}, or Steinberg, representation). By
\cite[Cor. 1.6]{DDMM23} (see also \cite[Prop. 3.5]{Grothendieck},
\cite{DokGalois} and \cite[Lemma 2.7]{BW}), for a curve $Y$ with
semistable reduction over $L$ one has an isomorphism of
$F_\lambda[\Gal_K]$-modules
\begin{equation}
  \label{eq:DDMM}
  \HH^1_{\text{\'et}}(Y_{\overline{K}},F_\lambda)\simeq
  \bigoplus_{\widetilde{Y}\in V}\HH^1_{\text{\'et}}(\widetilde{Y}_{\overline{k}},F_\lambda)\
  \oplus\ \HH^1(\Upsilon,\ZZ)\otimes_\ZZ \Sp_2 ,
\end{equation}
where $V$ is the set of irreducible components of $\Yb$ and $\Upsilon$
is its dual graph. All the terms of (\ref{eq:DDMM}) are stable under
the action of $\mubb_n$, so (\ref{eq:DDMM}) can be decomposed into
isotypical components.

The group $\Gamma=\mubb_n\times \Gal_K$ acts on $\Upsilon$. No element
of this group interchanges the two branches at a node of $\Yb$, since
$\mubb_n$ acts on them through opposite characters
(see Definition~\ref{def:adm}) and $\Gal_K$ preserves the two
components through the node whenever it fixes it.

By Theorem~\ref{thm:inertia}, as $\mubb_n \times \Gal_K$-modules,
\begin{equation}
  \label{eq:perm-modules}
  \mathscr{V}(\Upsilon)\otimes \overline{\QQ}_\ell=\bigoplus_{\s \in
    \Cl(\R)}\overline{\QQ}_\ell[V_\s], \qquad
  \mathscr{E}(\Upsilon)\otimes \overline{\QQ}_\ell=\bigoplus_{\tau}\overline{\QQ}_\ell[E_\tau],
\end{equation}
where $V_\s$ is the $\mubb_{d_\s}$-torsor of class $w_\s$ and $E_\tau$
is the $\mubb_{r_\tau}$-torsor of class $z_\tau$.

\begin{theorem}
  \label{thm:main-new}
  Let $\chi \in \widehat{\mubb_n}$ be a character of order $n$. Then:
  \begin{enumerate}
  \item There is an exact sequence of $\overline{\QQ}_\ell[\Gal_K]$-modules
    \begin{equation}
      \label{eq:graph-isotypic}
      0 \longrightarrow \HH^1(\Upsilon)^{\chi}\longrightarrow
      \bigoplus_{\tau\,:\,r_\tau=n}\chi \psi_{z_\tau}
      \longrightarrow \bigoplus_{\s\,:\,d_\s=n}\chi \psi_{w_\s}\longrightarrow 0,
    \end{equation}
    the first sum being over the singular points of $\Xb$ and the
    second one over the proper clusters.
  \item There is an isomorphism of $\overline{\QQ}_\ell[\Gal_K]$-modules
    \begin{equation}
      \label{eq:main-decomposition}
      \HH^{1}_{\text{\'et},\chi}(Y_{\overline{K}},\overline{\QQ}_\ell)\simeq
      \Big(\bigoplus_{\s \in
        \Cl(\R)}\HH^{1}_{\text{\'et},\chi}\big((\overline{Z}_\s)_{\overline{k}},\overline{\QQ}_\ell\big)\otimes
      \chi\eta^{\,\nu_\s}\Big)\ \oplus\ \Big(\HH^1(\Upsilon)^{\chi}\otimes
      \Sp_2\Big),
    \end{equation}
    where $\overline{Z}_\s$ is the curve (\ref{eq:Z-s}) over $k$. Moreover,
    \begin{equation}
      \label{eq:dim-component}
      \dim \HH^{1}_{\text{\'et},\chi}(\overline{Z}_\s)=\max\big\{\#\{\tau \in \Xb_\s
      \;:\; n \nmid \,e_\tau\}-2,\ 0\big\}.
    \end{equation}
  \end{enumerate}
\end{theorem}

\begin{proof}
  To prove part (1) take $\chi$-isotypic components in
  (\ref{eq:graph-exact}) applied to $\Upsilon$, using the description
  (\ref{eq:perm-modules}). Recall that if $T$ is a $\mubb_n$-torsor
  over $K$ of class $z \in K^\times/(K^\times)^n$ then, as
  $\mubb_n\times \Gal_K$-modules,
  \[
    \overline{\QQ}_\ell[T]=\bigoplus_{\chi \in \widehat{\mubb_n}} \chi\otimes
    \psi_z.
  \]

  Part (2) follows by taking $\chi$-isotypic components in
  (\ref{eq:DDMM}), grouping the components of $\Yb$ according to the
  component of $\Xb$ they lie above, and using
  Theorem~\ref{thm:inertia}(4). Formula (\ref{eq:dim-component}) follows from
  Lemma~\ref{lemma:dimension} applied to the superelliptic
  curve $\overline{Z}_\s$ of (\ref{eq:Z-s}) over $k$, whose
  ramification divisor is the set of special points of $\Xb_\s$ with
  multiplicities $e_\tau$.
\end{proof}

\begin{remark}
  \label{rem:virtual}
  Since $\Gal_K$ acts on $\Upsilon$ through a finite quotient
  (Theorem~\ref{thm:inertia}(1)), all the modules in
  (\ref{eq:graph-isotypic}) are semisimple, so the exact sequence
  splits. 
\end{remark}

\begin{corollary}
  \label{cor:new-part}
  Let $\Jac(\C)^{\new}$ denote the new part of the Jacobian of $\C$. Then
  \[
    \dim\big(\text{toric part of }\Jac(\C)^{\new}\big)=\varphi(n)\cdot \Big(\#\{\s
    \subsetneq \R \;:\; n \mid |\s|\} - \#\{\s \in \Cl(\R)\;:\;
    d_\s=n\}\Big),
\]
and
\[
  \dim \big(\text{abelian part of }\Jac(\C)^{\new}\big)=\frac{\varphi(n)}{2}\sum_{\s
      \in \Cl(\R)}\max\big\{\#\{\tau \in \Xb_\s \;:\; n \nmid
    e_\tau\}-2,\,0\big\}.
\]
\end{corollary}

\subsection{The conductor exponent}

Recall that the conductor exponent of a $\QQ_\ell[\Gal_K]$-module $V$ is
$f(V)=\dim V/V^{I}+\mathrm{Sw}(V)$, where $I$ is the inertia group. By
Theorem~\ref{thm:inertia} the curve $Y$ acquires semistable reduction over
$K(\pi^{1/e})$ with $e \mid n$, which is a tame extension because
$\Char(k)\nmid n$; hence every subquotient of
$\HH^1_{\text{\'et}}(Y_{\overline K},\QQ_\ell)$ is tamely ramified,
$\mathrm{Sw}=0$, and $f(V)=\dim V-\dim V^{I}$. Theorem \ref{thm:main-new} therefore
computes the conductor.

\begin{corollary}
  \label{cor:conductor}
  Let $\chi \in \widehat{\mubb_n}$ be a character of order $n$. Write
  $\delta_\s:=\dim \HH^1_{\text{\'et},\chi}(\overline{Z}_\s)$ as in
  \eqref{eq:dim-component}, let $\s(\tau)$ denote the larger of the two clusters meeting
  at a singular point $\tau$ of $\X$, and let $[P]$ be $1$ if $P$
  holds and $0$ otherwise. Then
  \begin{equation}
    \label{eq:conductor}
    f\big(\HH^1_{\text{\'et},\chi}\big)=
    \sum_{\substack{\s \in \Cl(\R)\\ n \nmid \nu_\s}}\delta_\s
    \ +\sum_{\tau \,:\, r_\tau=n}\big(2-[\,n \mid \nu_{\s(\tau)}]\big)
    \ -\sum_{\s \,:\, d_\s=n}\big(2-[\,n \mid \nu_\s]\big).
  \end{equation}
  Consequently $f(\Jac Y)=\sum_{\chi \neq 1}f(\HH^1_{\text{\'et},\chi})$,
  and the new part of $\Jac Y$ has conductor exponent
  $\varphi(n)\,f(\HH^1_{\text{\'et},\chi})$.
\end{corollary}

\begin{proof}
  We compute the inertia invariants of each summand of \eqref{eq:main-decomposition}. The curve
  $\overline{Z}_\s$ is defined over $k$, so $I$ acts on
  $\HH^1_{\text{\'et},\chi}(\overline{Z}_\s)\otimes \chi\eta^{\nu_\s}$
  through the character $\chi\eta^{\nu_\s}$, which is trivial on $I$
  if and only if $n \mid \nu_\s$; such a summand therefore contributes
  $0$ to the conductor, and a summand with $n \nmid \nu_\s$
  contributes its whole dimension $\delta_\s$. This is the first sum.

  Let $M:=\HH^1(\Upsilon)^\chi$. Since $(\psi \otimes \Sp_2)^I$ is
  $1$-dimensional for an unramified character $\psi$ and $0$ otherwise,
  $\dim (M \otimes \Sp_2)^{I}=\dim M^{I}$ and
  $f(M\otimes \Sp_2)=2\dim M-\dim M^{I}$. Now $I$ acts on the three
  terms of the exact sequence \eqref{eq:graph-isotypic} through a finite cyclic quotient,
  so they are semisimple as $I$-modules and \eqref{eq:graph-isotypic} splits as a sequence
  of $I$-modules; hence
  \[
    \dim M - \dim M^{I} =
    \sum_{\tau \,:\, r_\tau=n}\big(1-[\,\chi\psi_{z_\tau}
    \text{ unramified}]\big)-\sum_{\s \,:\, d_\s=n}\big(1-[\,\chi\psi_{w_\s}
    \text{ unramified}]\big),
  \]
  and the same identity without the bracketed terms computes
  $\dim M$. Finally $w_\s=\pi^{\nu_\s}\widetilde{u}_\s$ and
  $z_\tau=\pi^{\nu_{\s(\tau)}}\widetilde{c}_\tau$ with
  $\widetilde{u}_\s,\widetilde{c}_\tau$ units, by Theorem \ref{thm:inertia}(3) and
  \eqref{eq:w-z}, so $\chi\psi_{w_\s}$ is unramified if and only if
  $n \mid \nu_\s$, and $\chi\psi_{z_\tau}$ if and only if
  $n \mid \nu_{\s(\tau)}$. Adding $2\dim M-\dim M^I$ to the first sum
  gives (\ref{eq:conductor}).

  The last statement follows because $\HH^1_{\text{\'et}}=\bigoplus_\chi
  \HH^1_{\text{\'et},\chi}$, the trivial character contributing
  nothing, and because the right-hand side of (\ref{eq:conductor}) is
  unchanged when $\chi$ is replaced by $\chi^j$ with $\gcd(j,n)=1$: the
  conditions $n \mid \nu$, $r_\tau=n$ and $d_\s=n$ do not involve
  $\chi$, and neither does $\delta_\s$, by \eqref{eq:dim-component}.
\end{proof}

\begin{remark}
  Using $\dim \HH^1_{\text{\'et},\chi}=\#D-2$ of Lemma~\ref{lemma:dimension},
  (\ref{eq:conductor}) can be rewritten as
  \[
    f\big(\HH^1_{\text{\'et},\chi}\big)=(\#D-2)-\sum_{\substack{\s \in
        \Cl(\R)\\ n \mid \nu_\s}}\delta_\s-\dim
    \big(\HH^1(\Upsilon)^\chi\big)^{I},
  \]
  that is: the conductor counts the clusters whose $\nu_\s$ is not
  divisible by $n$, together with the cycles of $\Upsilon$.
\end{remark}

\section{Application: the Deligne--Mostow families}
\label{section:DM}

Let $r\ge 1$ be an integer and let $a,b_1,\ldots,b_{r},c$ be complex
numbers with $c\neq 0,-1,\ldots$. For $\vec{v} \in \ZZ^r$ denote by
$|\vec{v}|_1 = \sum_i |v_i|$. The Appell-Lauricella function
(\cite{zbMATH02681903}, \cite{MR481156}) $F_1$ of $r$ complex
variables $z_1,\ldots,z_{r}$ is defined by
\begin{equation}
  \label{eq:Lauricella}
  F_1(a,b_1,\ldots,b_{r};c|z_1,\ldots,z_{r}) = \sum_{\vec{v}}\frac{(a,|\vec{v}|_1)\prod_{j}(b_j,v_j)}{(c,|\vec{v}|_1)\prod_{j} v_j!} \prod_j z_j^{v_j},
\end{equation}
where the sum runs over $r$-tuples of non-negative integers and $(a,t)$
denotes the Pochhammer symbol
\[
 (a,t)= a(a+1)\cdots(a+t-1).
\]
The case $r=1$
corresponds to Gauss' hypergeometric function $_{2}F_1(a,b;c|z)$.  The
series converges if all $|z_i| < 1$ and admits the integral
representation (when $\Re(c)>\Re(a)>0$ and
$z_i \in \cc\setminus [1,\infty)$)
\begin{equation}
  \label{eq:Lauricella-integral}
  F_1(a,b_1,\ldots,b_{r};c|z_1,\ldots,z_{r})=\frac{\Gamma(c)}{\Gamma(a)\Gamma(c-a)}\int_1^\infty u^{\sum_i b_i-c}(u-1)^{c-a-1}\prod_{i=1}^{r}(u-z_i)^{-b_{i}}du.
\end{equation}
Let $n$ be a positive integer and let
$A_1,\cdots,A_{r+2} \in \{1,\cdots,n-1\}$ with
$\gcd(n,A_1,\dots,A_{r+2})=1$. For $\vec{z}=(z_1,\dots,z_{r+2})$ in the
configuration space of $r+2$ distinct points of $\mathbb{A}^1$, consider
the cyclic cover
\begin{equation}
  \label{eq:DM-family}
  \C_{\vec{z}}: \quad y^n=\prod_{i=1}^{r+2}(x-z_i)^{A_i}.
\end{equation}

Suppose that $a,c,b_1,\ldots,b_r$ are rational numbers. Then the
Appelll-Lauricella function is (up to a Jacobi motive) a period of
(\ref{eq:DM-family}), setting $n$ to be the least common denominator
of $a,c,b_1,\ldots,b_r$ and
\[
A_i = nb_i \text{ for }1 \le i \le r,\quad A_{r+1}=n(c-\sum b_i),\quad A_{r+2}=n(a+1-c).
\]
The family $Y_{\vec{z}}$ was studied by Deligne and Mostow in
\cite{DeligneMostow}.  Set $A_\infty := -\sum_{i=1}^{r+2} A_i \bmod n$ and
assume for simplicity that $n \nmid \sum_i A_i$ (otherwise there is a
change of variables satisfying this property that decreases by $1$ the
degree of the polynomial), so that $D=\{z_1,\dots,z_{r+2},\infty\}$. By
Lemma~\ref{lemma:dimension} the new part of $\Jac(\C_{\vec{z}})$ has
dimension $\frac{(r+1)\varphi(n)}{2}$ and for
$\chi \in \widehat{\mubb_n}$ a character of order $n$, the eigenspace
$\HH^{1}_\chi(\C_{\vec{z}},F)$ has dimension $r+1$.

The Deligne--Mumford compactification of the configuration space has
boundary divisors $\delta_S$ indexed by the subsets
$S\subseteq \{1,\dots,r+2\}$ with $2 \leq \#S \leq r+1$, the divisor
$\delta_S$ parametrizing the configurations in which the points
$\{z_i\}_{i \in S}$ come together. A description of the action of
inertia on the compactification follows from
Theorem~\ref{thm:main-new}. We content ourselves with giving an
explicit description of some particular instances. For the rest of the
section let $\O$ be a Henselian discrete valuation ring with
uniformizer $\pi$, residue field $k$ with $\Char(k)\nmid n$ and
$\mubb_n \subset K$.

\subsection{A single collapsing root}\label{subsection:single}
Fix $S \subseteq \{1,\dots,r+2\}$ with
  $2\leq \#S\leq r+1$ and consider a family (\ref{eq:DM-family}) with
  $z_i \in \O$ such that
  \begin{itemize}
  \item $z_i=a+\pi w_i$ for $i \in S$, with $a \in \O$ and
    $w_i \in \O$ having pairwise distinct reductions;
  \item the $z_i$ with $i \notin S$ have pairwise distinct reductions,
    all of them different from $\overline{a}$.
  \end{itemize}

  Under these hypotheses the set of proper clusters is
  $\Cl(\R)=\{\s,\R\}$ with $\s=\{z_i\}_{i \in S}$ of depth $1$ and
  $\R=\{z_1,\dots,z_{r+2}\}$ of depth $0$, and the decorated graph of
  $(\X,\mathcal{D})$ consists of two projective lines meeting at one
  point $\tau$: the component $\Xb_\R$ carrying the marked points
  $\overline{z}_i$ ($i \notin S$) with labels $A_i$ and $\infty$ with
  label $A_\infty$, and the component $\Xb_\s$ carrying the marked
  points $\overline{w}_i$ ($i\in S$) with labels $A_i$. Let
  $m_S:=\sum_{i\in S}A_i$, the label of $\tau$.

\begin{theorem}
  \label{thm:DM}
  With the notation above, set
  \[
    \overline{Z}_\R: \ y^n=(x-\overline{a})^{m_S}\prod_{i \notin
      S}(x-\overline{z}_i)^{A_i}, \qquad \overline{Z}_\s:\
    y^n=u_\s\prod_{i \in S}(x-\overline{w}_i)^{A_i},
  \]
  where $u_\s=\prod_{i\notin S}(\overline{a}-\overline{z}_i)^{A_i}$,
  and let $\chi \in \widehat{\mubb_n}$ be a character of order $n$. Then
  \[
    \HH^{1}_{\text{\'et},\chi}(\C_{\vec{z}},\overline{\QQ}_\ell)\simeq
    \HH^{1}_{\text{\'et},\chi}(\overline{Z}_\R)\ \oplus\
    \HH^{1}_{\text{\'et},\chi}(\overline{Z}_\s)\otimes \chi\eta^{\,m_S}\ \oplus\
    \big(\HH^1(\Upsilon)^{\chi}\otimes \Sp_2\big),
  \]
  where $\eta$ is the Kummer character attached to $\pi$. Furthermore
  \[
    \dim \HH^{1}_{\text{\'et},\chi}(\overline{Z}_\R)=r+1-\#S+\epsilon, \qquad \dim
    \HH^{1}_{\text{\'et},\chi}(\overline{Z}_\s)=\#S-2+\epsilon, \qquad \dim
    \HH^1(\Upsilon)^{\chi}=1-\epsilon,
  \]
  with $\epsilon=1$ if $n\nmid m_S$ and $\epsilon=0$ if $n \mid m_S$.
  Consequently the inertia group acts as follows:
  \begin{enumerate}
  \item If $n \nmid m_S$, the action is semisimple of order
    $\frac{n}{\gcd(n,m_S)}$; a generator of the tame inertia acts with
    eigenvalue $1$ with multiplicity $r+2-\#S$ and with eigenvalue
    $\chi(\exp\big(2\pi i\,m_S/n\big))$ with multiplicity
    $\#S-1$.
  \item If $n \mid m_S$, the action is unipotent with a single Jordan
    block of size $2$ and $r-1$ trivial blocks.
  \end{enumerate}
\end{theorem}

\begin{proof}
  Since $f$ is monic, $v(c)=0$; the cluster $\R$ has depth $0$ and no
  root lies outside it, so $\nu_\R=0$ and $u_\R=1$. Taking
  $\alpha_0=z_{i_0}$ with $i_0 \in S$ we get
  \[
    \nu_\s=0+1\cdot m_S+\sum_{i \notin S}A_i\,v(\alpha_0-z_i)=m_S,
  \]
  because $v(\alpha_0-z_i)=v(a-z_i)=0$ for $i \notin S$; the same
  computation gives $u_\s$. The children of $\R$ are the singletons
  $\{z_i\}$, $i \notin S$, with $\gamma=\overline{z}_i$, and $\s$,
  with $\gamma_\s=\overline{a}$; the children of $\s$ are the
  singletons $\{z_i\}$, $i \in S$, with
  $\gamma=\overline{w}_i$. Theorem~\ref{thm:components} then gives the
  two equations and Theorem~\ref{thm:main-new} proves the
  decomposition.

  The dimension formula follows from (\ref{eq:dim-component}). Note
  that $\Xb_\R$ has $r+4-\#S$ special points, with labels $A_i$
  ($i \notin S$), $A_\infty$ and $m_S$, and that $\Xb_\s$ has $\#S+1$
  special points, with labels $A_i$ ($i\in S$) and $-m_S$. The toric
  part formula follows from the fact that they all add up to $r+1$.

  To compute the image of inertia, note that the curves
  $\overline{Z}_\R$ and $\overline{Z}_\s$ are defined over $k$, so the
  inertia group acts trivially on their cohomology. If $\epsilon =1$,
  the only ramified contributions are the twist $\chi\eta^{m_S}$, of
  order $n/\gcd(n,m_S)$, while if $\epsilon =0$ the ramified
  contribution comes from the unipotent action on $\Sp_2$ (the class
  $z_\tau$ giving an unramified twist, as $\nu_\R=0$).
\end{proof}

\begin{remark}
  As previously mentioned, the case $r=1$ corresponds to the Gauss' hypergeometric function $_{2}F_{1}$. In this case the last theorem is a generalization of the results of \cite[Appendix A]{GPRV}.
\end{remark}

\subsection{A chain of collapsing roots}
\label{subsection:chain}

Suppose that the collapsing roots of the previous section collapse
again among themselves with one further root joining them at each new
rate. Explicitly, fix integers $k \geq 2$ and $m \geq 0$ with
$k+m=r+2$ and $\mu_1>\mu_2>\cdots>\mu_m>\mu_{m+1}:=0$, and consider a
family (\ref{eq:DM-family}) with
\begin{itemize}
\item $z_i=\pi^{\mu_1}w_i$ for $1 \leq i \leq k$, with $w_i \in \O$ of
  pairwise distinct reductions;
\item $z_{k+j-1}=\pi^{\mu_j}w_{k+j-1}$ with $w_{k+j-1}\in \O^\times$,
  for $2 \leq j \leq m+1$.
\end{itemize}
Put $\s_j:=\{z_1,\dots,z_{k+j-1}\}$ and $B_j:=A_{k+j-1}$. Under these
hypotheses the set of proper clusters is
$\Cl(\R)=\{\s_1 \subsetneq \cdots \subsetneq \s_{m+1}=\R\}$, with
$\s_j$ of depth $\mu_j$,
and the decorated graph of
$(\X,\mathcal{D})$ is a chain of $m+1$ projective lines. Write $m_j:=|\s_j|$, so that
$m_1=\sum_{i\leq k}A_i$ and $m_j=m_{j-1}+B_j$. Let $\tau_j$ be the node
joining $\Xb_{\s_j}$ to $\Xb_{\s_{j+1}}$, which carries the label
$m_j$, and set
\[
  \varepsilon_j:=\begin{cases} 1 & \text{if } n \nmid m_j,\\ 0 &
    \text{if } n \mid m_j,\end{cases} \qquad \text{ and }\qquad
  \omega_i:=\begin{cases} \overline{w_i}-\overline{w_1} & \text{if } i
    \leq k,\\ \overline{w_i} & \text{if } i>k.\end{cases}
\]
Note that $\varepsilon_{m+1}=1$, since $m_{m+1}=\sum_i A_i$ is not
divisible by $n$.

\begin{theorem}
  \label{thm:chain}
  With the notation above, set $u_{\s_j}:=\prod_{l>j}(-\omega_{k+l-1})^{B_l}$ and
  \begin{equation}
    \label{eq:chain-components}
    \overline{Z}_{\s_1}: \ y^N=u_{\s_1}\prod_{i=1}^{k}(x-\omega_i)^{A_i},
    \qquad
    \overline{Z}_{\s_j}: \ y^N=u_{\s_j}\,x^{m_{j-1}}(x-\omega_{k+j-1})^{B_j}
    \quad (j \geq 2),
  \end{equation}
  and let $\chi \in \widehat{\mubb_N}$ be of order $N$. Then
  \begin{equation}
    \label{eq:chain-nu}
    \nu_{\s_j}=\sum_{l=j}^{m}(\mu_l-\mu_{l+1})\,m_l
  \end{equation}
  and
  \[
    \HH^1_{\text{\'et},\chi}(Y_{\vec z},\overline{\QQ}_\ell) \simeq
    \bigoplus_{j=1}^{m+1}\HH^1_{\text{\'et},\chi}\big(\overline{Z}_{\s_j}\big)\otimes
    \chi\eta^{\,\nu_{\s_j}} \ \oplus \bigoplus_{\substack{1 \leq j \leq
        m\\ n \mid m_j}}\big(\chi\psi_{z_{\tau_j}}\otimes \Sp_2\big),
  \]
  where $\dim \HH^1_{\text{\'et},\chi}(\overline{Z}_{\s_1})=k+\varepsilon_1-2$
  and $\dim \HH^1_{\text{\'et},\chi}(\overline{Z}_{\s_j})=\varepsilon_{j-1}+\varepsilon_j-1$
  for $j \geq 2$. Consequently, writing
  $\xi_j := \chi\big(\exp(2\pi i\,\nu_{\s_j}/n)\big)$, a generator of
  the tame inertia acts as
  \[
    \bigoplus_{j=1}^{m+1}\xi_j\cdot \mathrm{Id}_{\delta_j} \ \oplus
    \bigoplus_{\substack{1 \leq j \leq m\\ n \mid
        m_j}}\xi_j\begin{pmatrix} 1&1\\0&1\end{pmatrix},
  \]
  $\delta_j$ denoting the above dimensions. In particular, if
  $n \nmid m_j$ for all $j \leq m$ the action is semisimple of order
  $n/\gcd(n,\nu_{\s_1},\dots,\nu_{\s_m})$, the eigenvalue $\xi_1$
  occurring with multiplicity $k-1$ and $\xi_2,\dots,\xi_{m+1}$ with
  multiplicity $1$; otherwise there is one Jordan block of size $2$ and
  eigenvalue $\xi_j$ for each $j \leq m$ with $n \mid m_j$.
\end{theorem}

\begin{proof}
  It mimics that of Theorem~\ref{thm:DM}. The decomposition follows
  from Theorem~\ref{thm:main-new}, let us compute the explicit
  dimensions and exponents appearing. Since $\s_j$ is a child of
  $\s_{j+1}$, Lemma 3.1 gives
  $\nu_{\s_j}-\nu_{\s_{j+1}}=(\mu_j-\mu_{j+1})m_j$, and
  (\ref{eq:chain-nu}) follows by summation from $\nu_\R=0$; the
  computation of $u_{\s_j}$ (defined in (\ref{eq:u})) is as before,
  the roots outside $\s_j$ are $z_{k+l-1}$ with $l>j$, for which
  $(z_1-z_{k+l-1})\pi^{-\mu_l}\equiv -\omega_{k+l-1}$. The children of
  $\s_j$ are, for $j\geq 2$, the cluster $\s_{j-1}$, of coordinate $0$
  and label $m_{j-1}$, and the singleton $\{z_{k+j-1}\}$, of
  coordinate $\omega_{k+j-1}$ and label $B_j$, and for $j=1$ the $k$
  singletons $\{z_i\}$, of coordinates $\omega_i$ and labels $A_i$, so
  (\ref{eq:Z-s}) proves (\ref{eq:chain-components}). The special
  points of $\Xb_{\s_j}$ are therefore its marked points and the nodes
  $\tau_{j-1}$ and $\tau_j$, of labels $m_{j-1}$ and $-m_j$; a point
  contributes to the abelian dimension (as in
  (\ref{eq:dim-component})) when its label is not divisible by $n$,
  proving the stated dimensions.

  By (\ref{eq:d-s}) and (\ref{eq:defis}) no cluster has $d_\s=n$ and
  $r_{\tau_j}=\gcd(n,m_j)$, so the toric part statement follows from
  Corollary~\ref{cor:new-part}. Finally $z_{\tau_j}$ is a unit times
  $\pi^{\nu_{\s_{j+1}}}$ (by definition) so if $n \mid m_j$ then
  $\nu_{\s_j}\equiv\nu_{\s_{j+1}} \bmod n$, explaining why the same
  scalar $\xi_j$ occurs in the abelian and in the toric summand.
\end{proof}

\begin{remark}
  \label{rem:chain-consecutive}
  The labels of $\Xb_{\s_j}$ add up to $0$ modulo $n$, so for $j\geq 2$
  the divisibilities $n \mid m_{j-1}$ and $n \mid m_j$ force
  $n \mid B_j$, which is impossible. Hence no two consecutive $m_j$ are
  divisible by $n$ and the toric part of $\HH^1_\chi$ has dimension at
  most $\lceil m/2\rceil$.
\end{remark}

\subsection{The case \texorpdfstring{$r=2$}{r=2}}
\label{subsection:r2}

The first case in which the base is a surface is $r=2$, that is the
family
\begin{equation}
  \label{eq:r2-family}
  Y_{\vec z}: \ y^n=(x-z_1)^{A_1}(x-z_2)^{A_2}x^{A_3}(x-1)^{A_4},
\end{equation}
with $A_i \in \{1,\ldots,n-1\}$ for $i=1,2,3,4$,
$\gcd(n,A_1,A_2,A_3,A_4)=1$ and $n \nmid A_1+A_2+A_3+A_4$, so that
$D=\{0,1,z_1,z_2,\infty\}$ and $A_\infty \equiv -(A_1+A_2+A_3+A_4)$. By Lemma
\ref{lemma:dimension} every eigenspace $\HH^{1}_{\text{\'et},\chi}$, with
$\chi$ of order $n$, has dimension $3$. We specialize the
main theorem to each of the boundary strata of $\mathcal{M}_{0,5}$.

The proper clusters are subsets of
$\{0,1,z_1,z_2\}$ of size at least two, and there
are exactly five possible cluster pictures. For a proper cluster $\s$
we abbreviate
\[
  \varepsilon_\s :=\begin{cases} 1 & \text{if } n \nmid |\s|,\\
    0 & \text{if } n \mid |\s|,\end{cases}
\]
and we write $\delta_\s := \dim \HH^1_{\text{\'et},\chi}(\overline Z_\s)$.

\begin{theorem}
  \label{thm:r2}
  Let $\chi$ be a character of $\mubb_n$ of order $n$.  There are five
  possible different cluster pictures, as described in
  Table~\ref{tab:r2}. In all cases, the number of clusters is at most
  $3$; the table contains the dimensions of the summands of
  (\ref{eq:main-decomposition}), where the triple
  $(\delta_\R,\delta_{\s'},\delta_\s)$ contains the information from the outermost
  cluster inwards. In particular,  a
  generator of the tame inertia acts on $\HH^{1}_{\text{\'et},\chi}$ by
  \[
    \bigoplus_{\s}\xi_\s \cdot \mathrm{Id}_{\delta_\s} \ \oplus
    \bigoplus_{\s \,:\, n \mid |\s|} \xi_{\hat\s}
    \begin{pmatrix}1&1\\0&1\end{pmatrix},
    \qquad \text{where }\xi_\s := \chi\big(\exp(2\pi i\,\nu_\s/n)\big),
  \]
  the second sum being over the toric nodes and $\hat\s$ denoting the
  parent of $\s$. 
\end{theorem}

\begin{table}[H]
  \centering\small
  \renewcommand{\arraystretch}{1.7}
  \begin{tabular}{@{}lll c@{}}
    \hline
    cluster picture & $\nu_\s$ & $(\delta_\R,\delta_{\s'},\delta_\s)$
    & toric\\
    \hline
    \rtwoA\ good reduction & --- & $\delta_\R=3$ & $0$\\
    \rtwoB\ vertical simple cusp & $\nu_\s=\mu(\s)|\s|$ &
    $(1+\varepsilon_\s,\ \varepsilon_\s)$ & $1-\varepsilon_\s$\\
    \rtwoC\ close collapsing roots & $\nu_\s=\mu(\s)|\s|$ &
    $(\varepsilon_\s,\ 1+\varepsilon_\s)$ & $1-\varepsilon_\s$\\
    \rtwoD\ different valuations &
    $\begin{array}{@{}l@{}}\nu_{\s'}=\mu(\s')|\s'|\\
       \nu_\s=\nu_{\s'}+\big(\mu(\s)-\mu(\s')\big)|\s|\end{array}$ &
    $(\varepsilon_{\s'},\ \varepsilon_\s+\varepsilon_{\s'}-1,\
    \varepsilon_\s)$ & $2-\varepsilon_\s-\varepsilon_{\s'}$\\
    \rtwoE\ two twins &
    $\begin{array}{@{}l@{}}\nu_\s=\mu(\s)|\s|\\
       \nu_{\s'}=\mu(\s')|\s'|\end{array}$ &
    $(\varepsilon_\s+\varepsilon_{\s'}-1,\ \varepsilon_\s,\
    \varepsilon_{\s'})$ & $2-\varepsilon_\s-\varepsilon_{\s'}$\\
    \hline
  \end{tabular}
  \caption{Possible cluster pictures when $r=2$}
  \label{tab:r2}
\end{table}

\bibliographystyle{plain}
\bibliography{sample}

@article {BW,
  AUTHOR =	 {Bouw, Irene I. and Wewers, Stefan},
  TITLE =	 {Computing {$L$}-functions and semistable reduction of
                  superelliptic curves},
  JOURNAL =	 {Glasg. Math. J.},
  FJOURNAL =	 {Glasgow Mathematical Journal},
  VOLUME =	 59,
  YEAR =	 2017,
  NUMBER =	 1,
  PAGES =	 {77--108}
}

@article {DM,
  author =	 {Deligne, P. and Mumford, D.},
  TITLE =	 {The irreducibility of the space of curves of given genus},
  JOURNAL =	 {Inst. Hautes \'Etudes Sci. Publ. Math.},
  FJOURNAL =	 {Institut des Hautes \'Etudes Scientifiques. Publications
                  Math\'ematiques},
  NUMBER =	 36,
  YEAR =	 1969,
  PAGES =	 {75--109}
}

@incollection {BCKLS20,
  AUTHOR =		 {Bouw, Irene and Coppola, Nirvana and Kılıçer, Pınarr and
                  Kunzweiler, Sabrina and Lorenzo García, Elisa and Somoza,
                  Anna},
  TITLE =		 {Reduction types of genus-3 curves in a special stratum of
                  their moduli space},
  BOOKTITLE =	 {Women in numbers {E}urope {III}---research directions in
                  number theory},
  SERIES =		 {Assoc. Women Math. Ser.},
  VOLUME =		 24,
  PAGES =		 {115--162},
  PUBLISHER =	 {Springer, Cham},
  YEAR =		 2021,
  MRCLASS =		 {14H10 (11G20 14H25 14H50 14Q05)},
  MRNUMBER =	 4417705,
  DOI =			 {10.1007/978-3-030-77700-5\_4},
  URL =			 {https://doi.org/10.1007/978-3-030-77700-5_4},
}

@incollection {Wewers,
    AUTHOR = {Wewers, Stefan},
     TITLE = {Deformation of tame admissible covers of curves},
 BOOKTITLE = {Aspects of {G}alois theory ({G}ainesville, {FL}, 1996)},
    SERIES = {London Math. Soc. Lecture Note Ser.},
    VOLUME = {256},
     PAGES = {239--282},
 PUBLISHER = {Cambridge Univ. Press, Cambridge},
      YEAR = {1999},
 
}

@incollection {RW,
    AUTHOR = {Romagny, Matthieu and Wewers, Stefan},
     TITLE = {Hurwitz spaces},
 BOOKTITLE = {Groupes de {G}alois arithm\'{e}tiques et diff\'{e}rentiels},
    SERIES = {S\'{e}min. Congr.},
    VOLUME = {13},
     PAGES = {313--341},
 PUBLISHER = {Soc. Math. France, Paris},
      YEAR = {2006},
}

@incollection {DDMM19,
    AUTHOR = {Dokchitser, Tim and Dokchitser, Vladimir and Maistret,
              C\'{e}line and Morgan, Adam},
     TITLE = {Semistable types of hyperelliptic curves},
 BOOKTITLE = {Algebraic curves and their applications},
    SERIES = {Contemp. Math.},
    VOLUME = {724},
     PAGES = {73--135},
 PUBLISHER = {Amer. Math. Soc., [Providence], RI},
      YEAR = {[2019] \copyright 2019},
      ISBN = {978-1-4704-4247-7},
   MRCLASS = {11G20 (05C75 14H45)},
  MRNUMBER = {3916736},
MRREVIEWER = {John\ L.\ Boxall},
       DOI = {10.1090/conm/724/14586},
       URL = {https://doi.org/10.1090/conm/724/14586},
}

@article {usersguide,
    AUTHOR = {Best, Alex J. and Betts, L. Alexander and Bisatt, Matthew and
              van Bommel, Raymond and Dokchitser, Vladimir and Faraggi, Omri
              and Kunzweiler, Sabrina and Maistret, C\'{e}line and Morgan,
              Adam and Muselli, Simone and Nowell, Sarah},
     TITLE = {A user's guide to the local arithmetic of hyperelliptic
              curves},
   JOURNAL = {Bull. Lond. Math. Soc.},
  FJOURNAL = {Bulletin of the London Mathematical Society},
    VOLUME = {54},
      YEAR = {2022},
    NUMBER = {3},
     PAGES = {825--867},
      ISSN = {0024-6093,1469-2120},
   MRCLASS = {11G20 (11G10 14D10 14G20 14H45 14Q05)},
  MRNUMBER = {4453743},
MRREVIEWER = {Davide\ Lombardo},
       DOI = {10.1112/blms.12604},
       URL = {https://doi.org/10.1112/blms.12604},
}

@article {DDMM23,
    AUTHOR = {Dokchitser, Tim and Dokchitser, Vladimir and Maistret,
              C\'{e}line and Morgan, Adam},
     TITLE = {Arithmetic of hyperelliptic curves over local fields},
   JOURNAL = {Math. Ann.},
  FJOURNAL = {Mathematische Annalen},
    VOLUME = {385},
      YEAR = {2023},
    NUMBER = {3-4},
     PAGES = {1213--1322},
      ISSN = {0025-5831,1432-1807},
   MRCLASS = {11G20 (11G10 14D10 14F20 14H45)},
  MRNUMBER = {4566695},
MRREVIEWER = {J\polhk{e}drzej\ Garnek},
       DOI = {10.1007/s00208-021-02319-y},
       URL = {https://doi.org/10.1007/s00208-021-02319-y},
}

@article {PV23,
    AUTHOR = {Pacetti, Ariel and Villanueva, Angel},
     TITLE = {Galois representations of superelliptic curves},
   JOURNAL = {Glasg. Math. J.},
  FJOURNAL = {Glasgow Mathematical Journal},
    VOLUME = {65},
      YEAR = {2023},
    NUMBER = {2},
     PAGES = {356--382},
      ISSN = {0017-0895,1469-509X},
   MRCLASS = {11G20 (11F80)},
  MRNUMBER = {4625990},
       DOI = {10.1017/S0017089522000386},
       URL = {https://doi.org/10.1017/S0017089522000386},
}

@book {Miranda,
    AUTHOR = {Miranda, Rick},
     TITLE = {Algebraic curves and {R}iemann surfaces},
    SERIES = {Graduate Studies in Mathematics},
    VOLUME = {5},
 PUBLISHER = {American Mathematical Society, Providence, RI},
      YEAR = {1995},
     PAGES = {xxii+390},
      ISBN = {0-8218-0268-2},
   MRCLASS = {14Hxx (14-01 30F99)},
  MRNUMBER = {1326604},
MRREVIEWER = {R.\ F.\ Lax},
       DOI = {10.1090/gsm/005},
       URL = {https://doi.org/10.1090/gsm/005},
}

@article {MR2005278,
    AUTHOR = {Archinard, Nat\'alia},
     TITLE = {Hypergeometric abelian varieties},
   JOURNAL = {Canad. J. Math.},
  FJOURNAL = {Canadian Journal of Mathematics. Journal Canadien de
              Math\'ematiques},
    VOLUME = {55},
      YEAR = {2003},
    NUMBER = {5},
     PAGES = {897--932},
      ISSN = {0008-414X,1496-4279},
   MRCLASS = {11G10 (14K20 33C05 33C65)},
  MRNUMBER = {2005278},
MRREVIEWER = {Noriko\ Yui},
       DOI = {10.4153/CJM-2003-037-4},
       URL = {https://doi.org/10.4153/CJM-2003-037-4},
}

@article {DokGalois,
    AUTHOR = {Dokchitser, Tim and Dokchitser, Vladimir and Morgan, Adam},
     TITLE = {Tate module and bad reduction},
   JOURNAL = {Proc. Amer. Math. Soc.},
  FJOURNAL = {Proceedings of the American Mathematical Society},
    VOLUME = 149,
      YEAR = 2021,
    NUMBER = 4,
     PAGES = {1361--1372},
      ISSN = {0002-9939},
   MRCLASS = {11G20 (11G07 11G10 11G25 14F20)},
  MRNUMBER = 4242296,
       DOI = {10.1090/proc/15067},
       URL = {https://doi.org/10.1090/proc/15067},
}

@book {Grothendieck,
    AUTHOR = {Grothendieck, Alexander},
     TITLE = {Groupes de monodromie en G\'eometrie Alg\'egrique SGA 7I)},
    SERIES = {Lecture Notes in Mathematics},
    VOLUME = {288},
 PUBLISHER = {Springer-Verlag},
      YEAR = {1972},
}

@article{DokModels,
  author  = {Dokchitser, Tim},
  title   = {Models of curves over discrete valuation rings},
  journal = {Duke Mathematical Journal},
  volume  = {170},
  number  = {11},
  pages   = {2519--2574},
  year    = {2021},
  doi     = {10.1215/00127094-2020-0079},
}

@article{GPRV,
  AUTHOR = {Golfieri Madriaga, Franco and Pacetti, Ariel and Rodriguez
                  Villegas, Fernando},
  TITLE = {On rank $2$ hypergeometric motives},
  NOTE = {With an appendix by Elisa Lorenzo Garc\'ia and Ariel
                  Pacetti},
  JOURNAL = {arXiv:2603.17978},
  YEAR = {2026},
}

@article{Helminck,
  AUTHOR = {Helminck, Paul Alexander},
  TITLE = {Invariants for trees of non-archimedean polynomials and
                  skeleta of superelliptic curves},
  JOURNAL = {Math. Z.},
  FJOURNAL = {Mathematische Zeitschrift},
  VOLUME = {301},
  YEAR = {2022},
  NUMBER = {1},
  PAGES = {1027--1053},
  DOI = {10.1007/s00209-021-02959-5},
}

@article{BDW23,
  TITLE = {Computing the {W}eil representation of a superelliptic curve},
  AUTHOR = {Bouw, Irene I. and Do, Duc Khoi and Wewers, Stefan},
  YEAR = {2023},
  JOURNAL = {arXiv:2304.08329},
}

@article {DeligneMostow,
    AUTHOR = {Deligne, Pierre and Mostow, George Daniel},
     TITLE = {Monodromy of hypergeometric functions and nonlattice
              integral monodromy},
   JOURNAL = {Inst. Hautes \'Etudes Sci. Publ. Math.},
    NUMBER = {63},
      YEAR = {1986},
     PAGES = {5--89},
}

@article{zbMATH02681903,
 author = {Lauricella, G.},
 title = {On hypergeometric functions of several variables.},
 fjournal = {Rendiconti del Circolo Matematico di Palermo},
 journal = {Rend. Circ. Mat. Palermo},
 issn = {0009-725X},
 volume = {7},
 pages = {111--158},
 year = {1893},
 language = {Italian},
 doi = {10.1007/BF03012437},
 zbMATH = {2681903},
 JFM = {25.0756.01}
}

@article {Picard,
    AUTHOR = {Picard, Emile},
     TITLE = {Sur des fonctions de deux variables ind\'ependantes analogues
              aux fonctions modulaires},
   JOURNAL = {Acta Math.},
  FJOURNAL = {Acta Mathematica},
    VOLUME = {2},
      YEAR = {1883},
    NUMBER = {1},
     PAGES = {114--135},
      ISSN = {0001-5962},
     CODEN = {ACMAA8},
   MRCLASS = {Contributed Item},
  MRNUMBER = {1554595},
       DOI = {10.1007/BF02415213},
       URL = {http://0-dx.doi.org.pugwash.lib.warwick.ac.uk/10.1007/BF02415213},
}

@article {MR481156,
    AUTHOR = {Terada, Toshiaki},
     TITLE = {Probl\`eme de {R}iemann et fonctions automorphes provenant des
              fonctions hyperg\'eom\'etriques de plusieurs variables},
   JOURNAL = {J. Math. Kyoto Univ.},
  FJOURNAL = {Journal of Mathematics of Kyoto University},
    VOLUME = {13},
      YEAR = {1973},
     PAGES = {557--578},
      ISSN = {0023-608X},
   MRCLASS = {33A30 (10D20 14D05)},
  MRNUMBER = {481156},
MRREVIEWER = {R.\ G\'erard},
       DOI = {10.1215/kjm/1250523325},
       URL = {https://doi.org/10.1215/kjm/1250523325},
}

\end{document}